\documentclass[english,a4paper,cleveref,nolineno]{socg-lipics-v2021}
\hideLIPIcs
\nolinenumbers
\usepackage{tcolorbox}
\usepackage{amsmath}
\usepackage{graphicx}
\usepackage{mathtools}
\usepackage{amssymb}
\usepackage{amscd}
\usepackage{amsthm}
\usepackage{eucal}
\usepackage{tikz-cd}
\usepackage{makecell}
\usepackage{makecell}
\usepackage{float}
\usetikzlibrary{fit}
\usetikzlibrary{arrows.meta}
\usetikzlibrary{shapes.geometric}
\usetikzlibrary{positioning}
\usetikzlibrary{calc}
\usepackage{blkarray}
\usepackage{booktabs}
\usepackage{graphicx} 
\usepackage{mathdots}
\usepackage{float}
\usepackage[algoruled,lined, boxed, noend, linesnumbered]{algorithm2e}
\SetKwInOut{Input}{Input}
\SetKwInOut{Output}{Output}
\DeclareMathSymbol{\minus}{\mathbin}{AMSa}{"39}

\newtcolorbox{importantbox}{
    colback=orange!5,
    colframe=orange!70!black,
    fonttitle=\bfseries,
    title=Key Insight,
    breakable
}

\newtcolorbox{notebox}{
    colback=blue!5,
    colframe=blue!50!black,
    fonttitle=\bfseries,
    title=Note,
    breakable
}

\newif\ifreviewnotes
\reviewnotestrue
\definecolor{reviewpink}{RGB}{195,35,110}

\newcommand{\blue}[1]{\textcolor{blue}{#1}}
\newcommand{\Sort}{\operatorname{Sort}}
\newcommand{\tagcol}{\mathsf{tagcol}}

\newcommand{\tamal}[1]		{{ \textcolor{red} {#1}}}
\newcommand{\shubhankar}[1]		{{ \textcolor{blue} {#1}}}
\newcommand{\cancel}[1]{}
\usepackage{soul,hyperref}
\usepackage[normalem]{ulem}

\newcommand{\N}{\mathbb{N}}
\newcommand{\R}{\mathcal{R}}

\newcommand{\im}{\text{im}\hspace{1pt}}

\newcommand{\field}{\Bbbk}

\newcommand{\Ccal}{\sf C}

\newcommand{\coker}{\mathrm{coker}}
\newcommand{\Down}[1]{\mathrm {Down}(#1)}
\newcommand{\M}{{\mathcal{M}}}
\newcommand{\gr}{\mathrm{gr}}

\newcommand{\CR}{\mathrm {CR}}
\newcommand{\PR}{\mathrm {PR}}
\newcommand{\NR}{\mathrm {NR}}
\newcommand{\GR}{\mathrm {GR}}
\newcommand{\low}{\mathrm{low}}

\newcommand{\lowM}{\mathrm{low}_{\!M}}
\newcommand{\lowR}{\mathrm{low}_{\!R}}
\newcommand{\lowD}{\mathrm{low}_{\!D}}
\newcommand{\pivM}{\mathrm{piv}_{\!M}}
\newcommand{\pivR}{\mathrm{piv}_{\!R}}
\newcommand{\pivD}{\mathrm{piv}_{\!D}}
\newcommand{\Col}{\mathrm{Col}}
\newcommand{\Row}{\mathrm{Row}}

\definecolor{gradeG}{RGB}{0,0,0}       
\definecolor{gradeUpset}{RGB}{220,0,0}   
\definecolor{gradeReduce}{RGB}{0,0,220}  

\nolinenumbers
\title{Computing Homology Presentations from 3-parameter Filtrations Efficiently}

\author{Tamal K. Dey}{Department of Computer Science, Purdue University, West Lafayette, USA}{tamaldey@purdue.edu}{https://orcid.org/0000-0001-5160-9738}{}

\author{Shubhankar Varshney}{Department of Computer Science, Purdue University, West Lafayette, USA}{svarshn@purdue.edu}{https://orcid.org/0009-0002-3544-0877}{}

\authorrunning{T. Dey, S. Varshney}

\Copyright{Tamal K. Dey and Shubhankar Varshney}



\funding{This research was partially supported by the National Science Foundation under 
 CCF-2437030 and DMS-2301360.}

\category{}

\supplement{}

\begin{document}

\maketitle

\begin{abstract}
  A free presentation of a persistence module ${\sf M}$ is a morphism (matrix) from a free module representing
  relations to another free module representing a set of generators for ${\sf M}$. Computing presentation
  of a homology module induced by an input filtration or a chain complex 
  is an essential step in multiparameter
  persistence for further postprocessing in topological data analysis (TDA). Considerable progress has been made in this respect for $2$-parameter persistence modules. The scenario
  for $3$-parameter is not settled as much. We propose and implement an algorithm for 
  computing this presentation efficiently. This efficiency is derived from (i) a non-trivial adaptation of
  an algorithm by Lesnick and Wright~\cite{lensickwright} for $2$-parameter that reduces matrices with
  a traversal order in tandem with its storage order, and (ii) a strategy akin to
  Kerber and Rolle~\cite{Kerber2020FastMP} for identifying and skipping 
  unnecessary reductions at certain grades. We present experimental results that significantly outperform {\sc Macaulay2} and {\sc Singular} for computing homology presentation in $3$-parameter.
\end{abstract}

\section{Introduction} \label{sec:introduction}
Multiparameter persistence in topological data analysis provides an avenue to analyze data that may
vary with two or more parameters. Multiparameter persistence is computationally more challenging than
one-parameter persistence because of its richer algebraic
structure~\cite{BBS26,miller2020}. It has wild representation type and admits
no complete discrete invariant~\cite{carlsson2007theory}. Nevertheless, progress has been made recently in multiparameter persistence computations though much of this computational progress is limited 
to 2-parameter~\cite{BLL23,Kerber2020FastMP,lensickwright} or to $0^{th}$ homology~\cite{MS25}. 
The case of 3-parameter is not that well developed though it is equally
important as 2-parameter in practice. Some of the roadblocks preventing  
efficient software design for 3-parameter persistence stem from the combinatorial expansion of the
supporting poset from $\N^2$ to $\N^3$,
and also the fact that kernels of maps between free modules in $3$-parameters
are not necessarily free as opposed to $1$- or $2$-parameter~\cite{BL23}.

Usually, in practice, we have a $d$-parameter simplicial filtration as input which is a collection $\{\mathcal K(g)\}_{g\in \N^d}$ of finite simplicial complexes related by inclusions;
$\mathcal K(g)\subseteq \mathcal K(g')$ whenever $g\leq g'$ in the product order of $\N^d$. Such a filtration induces
a chain complex, i.e., a sequence of chain modules $\Ccal_p$ connected by boundary maps $\partial_p$
 \begin{eqnarray}
       \Ccal: \dots \rightarrow \Ccal_{p+1} \xrightarrow{\partial_{p+1}} \Ccal_p \xrightarrow{\partial_{p}} \Ccal_{p-1} \rightarrow \dots
\mbox{ such that $\partial_p \circ \partial_{p+1} = 0\ \ \forall p$}.
\label{eq:chain-complex}
\end{eqnarray}
One considers the homology ${\sf H}_p(\Ccal;\field)=\ker(\partial_p)/\im(\partial_{p+1})$ 
of such a chain complex under a suitable field $\field$ as the persistence module
of interest. One of
the main goals is to compute an invariant for this induced persistence module which can be used as a signature of the input data. Some of these invariants such as indecomposables in a decomposition~\cite{DJK25,DX22}, Betti tables~\cite{BLL23,FKR23,lensickwright,MS25,OS24}, generalized barcode~\cite{BOO25,DL26,KM21} benefit from or require
an intermediate structure called \emph{presentation} of the homology. This is a matrix $[\gamma]$ representing
a map ${\sf F_1}\stackrel{\gamma}{\rightarrow} {\sf F_0}$ between two free modules so that ${\sf H}_p(\Ccal;\field)\cong \coker(\gamma)$.
We are usually interested in \emph{minimal presentation}, which removes redundancies.

Building on the pioneering algorithm of Lesnick and Wright~\cite{lensickwright},
subsequent work has adapted techniques that proved effective in $1$-parameter
persistence, including \emph{chunk reduction}~\cite{FKR23} and cohomology-based
computations~\cite{BLL23}, to compute presentations more efficiently in
$2$-parameter persistence. Publicly available software includes {\sc Rivet}~\cite{rivet},
{\sc Mpfree}~\cite{MPFREE}, {\sc 2Pac}~\cite{2Pac}, and {\sc Multipers}~\cite{LS24}. The scenario for $3$-parameter, in contrast, is not settled as much. In a short abstract, Bender et al.~\cite{multi_pres} claim an algorithm based on Gr\"{o}bner basis computation~\cite{multi_pres} whose asymptotic complexity looks reasonable though no details are available and we could not run its associated software Muphasa~\cite{muphasa} on even small data sets successfully. To appreciate the
difficulty in going from $2$-parameter to $3$-parameter, consider a simplicial complex of, say,
1000 simplices. In $2$-parameter, this may roughly require $1000^2=1$ million grid points whereas
in $3$-parameter, it may require $1000^3=1$ billion grid points. So, one needs to tame down
this requirement substantially to have any usable software in practice. We present a framework
to achieve this goal.

Main tasks for computing presentations from a given chain complex as in \eqref{eq:chain-complex} involve
reductions of matrices $\partial_{p+1}$, $\partial_p$ and other matrices constructed out of them.
At every grade of the parameter space, if we reduce the original input matrices, many reductions
are repeated, leading to costly computations. Lesnick-Wright algorithm in $2$-parameter
avoids this costly computation by choosing a clever traversal order (lexicographic order)
of the grades that works in tandem with a co-lexicographic order for the storage of the
columns of the matrices. Together, these orders allow columns reduced at earlier grades to be reused
at later grades, with each reduction step strictly decreasing the pivot row
index of the column being reduced. Unfortunately, similar
orders for $3$-parameter do not guarantee such monotonic reductions.
Nevertheless, we show that there are traversal and storage
orders for $3$-parameters which can avoid repeated reductions if we use an extra helper matrix.
The entire mechanism of decreasing the number of reductions needs more argument that is not
merely a straightforward extension of the approach taken for $2$-parameter. 

Efficient computation in practice requires more than a traversal order coordinated with the column storage order. Akin to a strategy of~\cite{Kerber2020FastMP}
in $2$-parameter, we also introduce a technique of
\emph{grade skipping} which makes our software more efficient. We present
several experimental results and show that our software named {\sc Trideb} is faster and use less memory than the state-of-the art software {\sc Macaulay2}~\cite{M2} and {\sc Singular}~\cite{singular}.

\section{Background}
We consider $d$-parameter persistence modules graded by $\N^d$. We label the coordinate axes \(x_1,\ldots,x_d\) and write \(g_{x_i}\) for the $i^{th}$ coordinate of a grade \(g\). The set $\N^d$ is equipped with the usual product order $\leq_{\N^d}$ where $g=(g_{x_1},...,g_{x_d}) \leq_{\N^d} g'=(g'_{x_1},...,g'_{x_d})$ iff $g_{x_i}\leq g'_{x_i}\ \ \forall i\in [d]$. Strict order $<_{\N^d}$ and equality $=_{\N^d}$ are defined similarly.
Let $\mathcal R=\field[x_1, \cdots, x_d]$ be a polynomial ring over $d$ variables and let $\mathcal R(-g)$ denote its associated free module generated at $g\in \N^d$.

\begin{definition}
A \(d\)-parameter persistence module is an \(\mathbb N^d\)-graded \(\mathcal R\)-module \(\mathsf M=\bigoplus_{g\in\mathbb N^d}\mathsf M_g\), where each \(\mathsf M_g\) is a vector space over $\field$. For each \(i\in[d]\), multiplication by \(x_i\) maps \(\mathsf M_g\) into \(\mathsf M_{g+e_i}\), where \(e_i\) is the \(i\)th standard unit vector.
\end{definition}
We call a persistence module $\sf M$ \emph{finitely generated}
if there exists a finite set of elements $\{u_1, \cdots, u_n\}\subseteq {\sf M}$ such that each element $m\in {\sf M}$ can be written as an $\mathcal R$-linear combination of these elements, i.e. $m=\sum_{i=1}^n \alpha_i u_i$ with $\alpha_i\in \mathcal R$. 
We call this set $\{u_i\}$ a \emph{generating set} of $\sf M$.  
In this paper, we assume that all modules are finitely generated.
Such modules always admit a minimal generating set. 
We call $\sf M$ \emph{free} if it is generated freely by its generators.
 \begin{definition}
     A \emph{chain complex} is a sequence of abelian groups with \emph{boundary maps} : 
     \begin{equation}
        \dots \rightarrow A_{n+1} \xrightarrow{\partial_{n+1}} A_n \xrightarrow{\partial_{n}} A_{n-1} \rightarrow \dots \mbox{   such that $\partial_n \circ \partial_{n+1} = 0\ \ \forall n$.}
     \end{equation}
   
 \end{definition}
 Consider a chain complex induced by a $d$-parameter filtration $\mathcal{K}=\{\mathcal K(g)\}_{g\in \N^d}$ which is a collection of
simplicial complexes such that $\mathcal K(g) \subseteq \mathcal K(g')$ if $g \leq g'$. For each grade \(g\), let \(\sf C_p(g;\field)\) be the \(\field\)-vector space with the \(p\)-simplices of \(\mathcal K(g)\) as a basis. The filtration gives rise to the graded chain module $\Ccal_p \;=\; \underset{g \in \mathbb{N}^d}{\bigoplus} \Ccal_p(g;\field)$, where multiplication by \(x_i\) is induced by the inclusion \(\mathcal K(g)\hookrightarrow\mathcal K(g+e_i)\) on the summand at grade \(g\). This gives a graded chain complex:

\begin{equation}
\cdots\Ccal_{p+1} \xrightarrow{\partial_{p+1}} \Ccal_{p} \xrightarrow{\partial_{p}} \Ccal_{p-1}\xrightarrow {\partial_{p-1}}\cdots
\label{eq:chain-cpx}
\end{equation}
where $\partial$'s are the graded boundary maps $\partial_p=\bigoplus_g (\partial_p)_g: \Ccal_{p}\rightarrow \Ccal_{p-1}$.
We concentrate on the short segment $\Ccal_{p+1} \xrightarrow{\partial_{p+1}} \Ccal_{p} \xrightarrow{\partial_{p}} \Ccal_{p-1}$ giving the 
homology module 
$
{\sf H}_p=\ker \partial_{p}/\operatorname{im} \partial_{p+1}.
$
The input chain modules \(\Ccal_p\) need not be free, which complicates the matrix representation of the boundary maps. To alleviate this problem,
we can use the technique of Chachólski \emph{et al.}~\cite{chacholski2017combinatorial} to convert the short segment to a segment of free modules 
(as done in~\cite{Kerber2020FastMP,lensickwright}):
\begin{equation}
\Ccal_{p+1}' \xrightarrow{d_{p+1}} \Ccal_p'\xrightarrow{d_p} \Ccal_{p-1}' 
\label{eq:chain-cpx'}
\end{equation}
so that $\ker d_p/\operatorname{im} d_{p+1} \cong \ker \partial_{p}/\operatorname{im} \partial_{p+1}={\sf H}_p$.

For complexity analysis, we assume that the input size is measured by
$N=\sum_i \operatorname{rank} \Ccal_i'$. So, if $[d_p]$ is an $m\times n$ matrix and $[d_{p+1}]$ is
an $n\times r$ matrix, then $N=m+n+r$.

{\bf Homology presentation for chain complex}:
Given a short chain complex as in \eqref{eq:chain-cpx'}, our goal is to compute a
presentation of the homology module ${\sf H}_p$, which is
a map $\gamma$ between two free modules ${\sf F}_1$, ${\sf F}_0$ so that
\begin{equation}
{\sf F}_1 \stackrel{\gamma}{\longrightarrow} {\sf F}_0\twoheadrightarrow {\sf H}_p, \mbox{ with } \coker(\gamma)\cong {\sf H}_p.
\label{eq:present}
\end{equation}
We further want to compute a \emph{minimal} presentation where both $\sf F_0$ and $\sf F_1$
have the minimal rank possible among all presentations.

Let $S=\{s_1,\dots,s_n\}$ and $B=\{b_1,\dots,b_m\}$
be homogeneous generating sets of $\im d_{p+1}$ and
$\ker d_p$, respectively with $\deg s_i$ and $\deg b_i$ denoting their birth grades. Set
\[
 {\sf F_S}=\bigoplus_{j=1}^n\R(-\deg s_j),\qquad
 {\sf F_B}=\bigoplus_{i=1}^m\R(-\deg b_i),
\]
with homogeneous bases $\{e_j\}$ and $\{e'_i\}$ of
degrees $\deg s_j$ and $\deg b_i$, respectively.
We get graded surjections
\[
  \rho:{\sf F_S}\twoheadrightarrow\im d_{p+1},
  \qquad \rho(e_j)=s_j,
  \qquad
  \phi:{\sf F_B}\twoheadrightarrow\ker d_p,
  \qquad \phi(e'_i)=b_i.
\]
Since each $s_j$ belongs to $\ker d_p$, we can write it as $s_j=\sum_{i=1}^m c_i^j b_i$ where each nonzero coefficient \(c_i^j\) is a monomial of degree \(\deg s_j-\deg b_i\).
Define the graded map
\[
  \pi:{\sf F_S}\longrightarrow\ker d_p,\qquad
  \pi(e_j)=s_j=\sum_{i=1}^m c_i^j b_i.
\]
Writing $\iota:\im d_{p+1}\hookrightarrow\ker d_p$,
we have $\pi=\iota\circ\rho$, and hence
$\coker(\pi)=\ker d_p/\im d_{p+1}={\sf H}_p$
as graded modules.

For $d\geq3$, $\ker d_p$ need not be free.
Choose a finite and graded free presentation
\begin{equation}
 {\sf F_T}\xrightarrow{\varphi}{\sf F_B}
 \xrightarrow{\phi}\ker d_p\longrightarrow0.
 \label{eq:kernel-presentation}
\end{equation}
Using the chosen coefficients, define the graded lift
\[
  \tilde\pi:{\sf F_S}\longrightarrow {\sf F_B},\qquad
  \tilde\pi(e_j)=\sum_{i=1}^m c_i^j e'_i,
  \qquad \phi\circ\tilde\pi=\pi.
\]
The following diagram commutes, all maps preserve degrees,
and the bottom row is exact:
\[
\begin{tikzcd}[row sep=large,column sep=large]
  & \im d_{p+1}\arrow[d,hook,"\iota"']
  & {\sf F_S}\arrow[l,two heads,"\rho"']
        \arrow[d,"\tilde\pi"]\arrow[dl,"\pi" description] & \\
  0 & \ker d_p\arrow[l]
    & {\sf F_B}\arrow[l,two heads,"\phi"']
    & {\sf F_T}\arrow[l,"\varphi"']
\end{tikzcd}
\]

\begin{proposition}
\label{prop:homology-mat}
The block map
$
  [\gamma]=[\tilde\pi\ \ \varphi ]:
  {\sf F_S}\oplus {\sf F_T}\longrightarrow {\sf F_B},
  \quad (v,w)\longmapsto\tilde\pi(v)+\varphi(w),
$
gives a free presentation of ${\sf H}_p$.
\end{proposition}

\begin{proof}
Let $q:\ker d_p\twoheadrightarrow {\sf H}_p$ be the graded quotient map.
Since $\phi$ is surjective, so is $q\circ\phi$. We show that
\[
  \ker(q\circ\phi)=\im\tilde\pi+\im\varphi.
\]
By commutative diagram we have $\phi\circ\tilde\pi=\pi$ and since $\im\pi=\im d_{p+1}$ we get
that $q\circ\phi$ vanishes on $\im\tilde\pi$. Also as $\im\varphi=\ker\phi$ we get that $q\circ\phi$ vanished on $\im\varphi$. Thus
\[
  \im\tilde\pi+\im\varphi\subseteq\ker(q\circ\phi).
\]
Conversely, let $u\in\ker(q\circ\phi)\subseteq {\sf F}_B$. Since, $q$ is a quotient map we have that $\phi(u)\in\im d_{p+1}=\im\pi$, so there exists
$v\in {\sf F}_S$ such that
\[
  \phi(u)=\pi(v)=\phi(\tilde\pi(v)).
\]
Hence $u-\tilde\pi(v)\in\ker\phi=\im\varphi$, proving the claim.

Since all maps preserve degrees, the sequence
\[
  {\sf F}_S\oplus {\sf F}_T
  \xrightarrow{[\ \tilde\pi\ \ \varphi\ ]}{\sf F}_B
  \xrightarrow{q\circ\phi}{\sf H}_p\longrightarrow 0
\]
is exact in the graded category. As ${\sf F}_S$, ${\sf F}_T$, and ${\sf F}_B$
are graded free modules, the block map gives a graded free
presentation of ${\sf H}_p$.
\end{proof}

\noindent
The columns of $\tilde\pi$ encode the boundary generators in terms of
$B$, while the columns of $\varphi$ encode the relations among the
generators in $B$. Both are therefore needed to
present ${\sf H}_p$. 
\cancel{
The construction is independent of the chosen lift:
if $\tilde\pi'$ is another lift of $\pi$, then
$\im(\tilde\pi'-\tilde\pi)\subseteq\ker\phi=\im\varphi$, and hence
$
  \im\tilde\pi'+\im\varphi=\im\tilde\pi+\im\varphi.
$
}
\section{Overview of our approach}
\label{sec:overview}
It follows from Proposition~\ref{prop:homology-mat} that
our main task is to compute the matrix $[\tilde{\pi} \ \ \varphi]$ giving a presentation of ${\sf H}_p$.
Reducing $[\tilde{\pi} \ \ \varphi]$ and eliminating redundant rows and columns
produces a minimal presentation. All of the routines below
use a common routine called {\sc Trident} (acronym for Trigraded Degree-wise New-reduction Technique.) for trigraded reductions (Section~\ref{sec:trident}). Details of
the subroutines are given in Appendix~\ref{sec:pseudocode} which together give the final algorithm {\sc Trideb}
(acronym for Trigraded Degree-wise Bookkeeping).

\begin{itemize}
    \item \textbf{ImGen} routine takes a matrix representing the map $d_{p+1}$ as input and outputs a minimal generating set of $\im\,d_{p+1}$. We reduce the boundary matrix $[d_{p+1}]$ using {\sc Trident} (Section~\ref{sec:trident}). The non-zero columns that survive reduction at their birth grades are captured and form the minimal generators of the image. These columns together
    form a graded output matrix $I=[\im\,d_{p+1}]$.
    
    \item \textbf{KerGen} routine takes a matrix representing the map $d_p$ as input
    and outputs a generating set of $\ker\, d_p$, as a matrix $[\ker\,d_p]$.
    In this routine we reduce $[d_p]$ with an auxiliary matrix, $V$ (initialized as an identity matrix with same column size as $[d_p]$). 
    Every column operation applied to $[d_p]$ during {\sc Trident} is simultaneously applied to $V$. When a column in $[d_p]$ reduces to zero, 
    the corresponding column in $V$ records the linear combination of original $p$-simplices that forms a cycle. These columns are captured into the matrix~$K=[\ker\,d_p]$. 
   
    \item \textbf{Pres} routine takes two matrices $I=[\im(d_{p+1})]$ and $K=[\ker(d_p)]$ and outputs a presentation matrix $P=[\tilde \pi \ \ \varphi]$ for the homology group. The matrix $[\varphi]$ captures the relations in $\ker\, d_p$. To compute $[\varphi]$, we reduce $[\ker\, d_p]$ with an  auxiliary matrix. During this
    reduction, when a column of $[\ker\, d_p]$ \cancel{$R$ (initialized to $[\ker\, d_p]$)} reduces to zero, the corresponding $V$-column represents a relation among the generators of $\ker\, d_p$. These columns together form the matrix
    $[\varphi]$. To obtain $[\tilde \pi]$, we reduce each column of $[\im d_{p+1}]$ against $[\ker\, d_p]$ to express the boundaries in terms of the cycle generators. Concatenating both gives $P=[\tilde \pi \ \ \varphi]$.
    
    \item \textbf{MinPres} routine takes the matrix $P$ and minimizes it.
    A column and its pivot row form a \emph{local pair} 
    if both of their grades are the same. Such pairs represent free summands that can be canceled. \textbf{MinPres} first cancels local pairs. It then uses {\sc Trident} to compute minimal generating set for the remaining columns.
\end{itemize}

The computation pipeline of {\sc Trideb} is summarized below. Steps~1({\sc ImGen}) and~2 ({\sc KerGen}) can be run concurrently. 
Their results feed into Step~3 ({\sc Pres}), which produces a presentation that may not
be minimal, and Step~4 ({\sc MinPres}) minimizes it.

\begin{figure}[H]
\centerline{\includegraphics[width=0.9\textwidth]{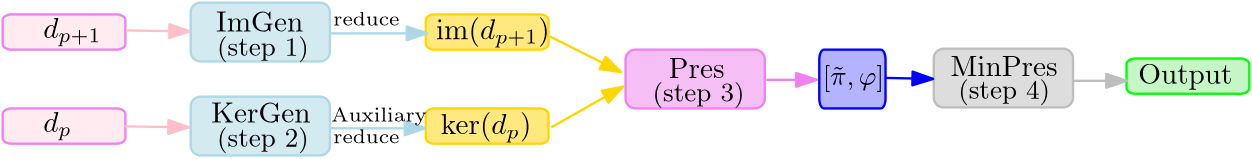}}
\caption{The four-step pipeline for {\sc Trideb} computing minimal presentations.}
\label{fig:pipeline}
\end{figure}

\subsection{\texorpdfstring{$3$-parameter}{3-parameter}}
\label{sec:3-parameter}
Now we specialize the general approach outlined in previous sections
to homology modules induced by $3$-parameter filtrations. Let the induced homology
module in dimension $p$ be denoted as ${\sf H}_p$. After applying the necessary conversions~\cite{chacholski2017combinatorial}, let ${\sf H}_p$ be given implicitly as a chain complex of free $3$-parameter modules
\begin{center}
  $\displaystyle \Ccal'_{p+1} \xrightarrow{d_{p+1}} \Ccal'_p \xrightarrow{d_p} \Ccal'_{p-1} $
  \label{eq:free_chain_complex}
\end{center}
with ${\sf H}_p \cong \ker(d_p)/\im(d_{p+1})$. Since the modules are free, we can choose a basis and represent the maps $d_{p+1}$ and $d_p$ as graded matrices $[d_{p+1}]$ and $[d_p]$, respectively.  The grades in rows and columns in both matrices come from $\mathbb{N}^3$. We store only the scalar coefficient of each homogeneous matrix
entry, as the associated monomial can be recovered trivially using the grades of the corresponding column and row. For the encoding of ${\sf H}_p$ up to isomorphism, it is sufficient to keep only grade labels for columns. The row labels of $[d_p]$ are not needed, and the row labels of $[d_{p+1}]$ are the same as the column labels of $[d_p]$. These labels appear in some linear order (Definition~\ref{def:lexicographic}) to make 
such matrices \emph{trigraded} (Definition~\ref{def:trigrade}). Throughout this paper we will assume that the underlying field $\field=\mathbb{F}_2$.

\begin{definition}
Let \(D\) be a matrix whose columns and rows are labeled by grades in \(\mathbb N^3\). Write \(\operatorname{gr}(j)\) for the grade of column \(j\). We require that the column grades and their indices
 satisfy two conditions:
(i) If \(\operatorname{gr}(i)<_{\mathbb N^3}\operatorname{gr}(j)\), then \(i<j\) and
(ii) Columns of the same grade form a contiguous block. Row grades and their indices also satisfy these two conditions.
We call a matrix with such a labeling trigraded.
\label{def:trigrade}
\end{definition}

Given a trigraded matrix $D$, the increasing order of column indices is the storage order. The traversal order is the order in which the algorithm processes the columns. It respects the poset order and contiguity on the grades that occur in \(D\).

If $D$ is a trigraded matrix then we denote the $j^{th}$ column of $D$ as $D^j$ and consequently  $\gr(j) \in \mathbb{N}^3$ denotes its label. We usually say that a column $D^j$ is at $g$ if $\gr(j)=g$. Given $g \in \mathbb{N}^3$, we let $D_g$ and $D_{\leq g}$  denote the trigraded submatrix of $D$ that consists of columns $D^j$ where $\gr(j)=g$ and $\gr(j)\leq g$ respectively. Furthermore, we use $\lowD(j)$ to denote the last non-zero row index in the column $D^j$. By convention, $\low$ of an empty column is $-1$.

\cancel{
\begin{definition}
    Given a trigraded matrix $R$, its column $R^j$ is called reduced or more specifically reduced by a set (possibly empty) of columns $\{R^i|i<j\}$ with left-to-right (L-R) column additions if
    $R^j$ is obtained by adding columns in  $\{R^i|i<j\}$ to $R^j$. 
\end{definition}
}

In our algorithm, we will reduce columns of two matrices denoted $M$ and $R$ 
by left-to-right (L-R) column additions. Similar to $1$-parameter persistence,
we need a notion of complete reduction of a column $R^j$ which corresponds
to its reduction in the submatrix $R_{\leq \gr(j)}$. 
This intuition is formally stated in definition \ref{def:Mgreduced}.

\cancel{Consider the following procedure that takes a trigraded matrix $M$ and outputs a matrix
$R:=$ {\sc Reduce}$(M,g)$, called $(M,g)$-reduced.
It is the matrix which we get by reducing the submatrix $M_{\leq g}$ with only L-R column additions. 
}

\begin{algorithm}[H]
\small
\DontPrintSemicolon
\caption{{\sc Reduce}$(M,g)$}
\label{alg:reduce}
\Input{An $m \times n$ trigraded matrix $M$ and a grade $g$}
\Output{Matrix $M$ with $M_{\leq g}$ reduced and $M^j$ unchanged whenever $\gr(j)\nleq g$}

$L \gets \{j \ | \ \gr(j) \leq g\};$\;

\ForEach{$j \in L$ in increasing order}{
  \While{$M^j \neq 0$ and $\exists i\in L \mbox{ with } i<j$ s.t. $\lowM(j) ==\lowM(i)$}{
    $M^j \gets M^j + M^i$;\;
  }
}
return $M$\;
\end{algorithm}
The algorithm {\sc Reduce} changes the input matrix $M$. In our definition below and later it is important to keep the original matrix $M$ to be separated from the
matrix that keeps on changing. So, we write $\M$ to denote the original input matrix $M$ which does not change.
\begin{definition}
    A column $R^j$ in a matrix $R$ is
called $(\M,g)$-reduced if
\[
R^j=\M^j+
\sum_{\substack{i<j\\\gr(i)\leq g}}
\lambda_{ij}\M^i
\qquad\text{and}\qquad
\lowR(j)=\low_{\overline{M}}(j),
\]
where $\overline{M}:=\operatorname{Reduce}(\M,g)$ and
$\lambda_{ij}\in \{0,1\}$.
\label{def:Mgreduced}
\end{definition}
The goal is to compute the necessary kernels and images of input matrices as described in section~\ref{sec:overview} correctly. A way to accomplish this objective is by reducing a trigraded matrix $\M$ grade-by-grade in a fashion that when we finish processing a grade $g$, all the columns with grades $g'\leq g$ are $(\M,g)$-reduced as defined above. We observe (proof in Appendix):
\begin{proposition}
    Suppose that for every $j$ where $\gr(j)\leq g\ $ we have a grade $g' \leq g$ so that $R^j$ is either $(\M,g')$-reduced or $R^j=\M^j$. Then, denoting $\bar{R}$={\sc Reduce}$(R,g)$, we have that all columns of $\bar{R}_{\leq g}$ are $(\mathcal M,g)$-reduced. 
\label{prop:valid-reduction}
\end{proposition}
\begin{proof}
Let $\overline{M}=\operatorname{Reduce}(\M,g)$ and
$\overline{R}=\operatorname{Reduce}(R,g)$.
By hypothesis, each column $R^j$ with $\gr(j)\leq g$
is $(\M,g^j)$-reduced for some $g'\leq g$ or $R^j=\M^j$.
Since reduction uses only L-R additions among columns
whose grades lie in the downset of $g$, each column
$\overline{R}^j$ with $\gr(j)\leq g$ has the form
\[
\overline{R}^j=\M^j+
\sum_{\substack{i<j\\\gr(i)\leq g}}
\lambda_{ij}\M^i.
\]
It remains to show that
$\operatorname{low}(\overline{R}^j)
=\operatorname{low}(\overline{M}^j)$
for every such index $j$.

We proceed by induction from left to right over
the indices $j$ satisfying $\gr(j)\leq g$.
For the leftmost such index $j_0$, both output
columns equal $\M^{j_0}$, so their pivots agree.
Assume the pivots agree for all preceding indices
$i<j$ with $\gr(i)\leq g$, and let $P$ be the
common pivot set of their nonzero columns.

The L-R column additions preserve every prefix span.
Thus the columns indexed by $i\leq j$ with
$\gr(i)\leq g$ span the same space in $\overline{R}$
and $\overline{M}$. Since both families are reduced,
their nonzero pivot sets are determined by this span. Hence these
pivot sets coincide. The preceding columns already
have the same pivot set $P$, so the columns at
index $j$ are either both zero or both have the
same additional pivot. This establishes the
inductive step.

Thus both conditions of the definition hold for
every column of $\overline{R}_{\leq g}$, proving
the proposition.
\end{proof}

Let $G$ be the set of column grades of $\M$. Along each axis,
reindex the distinct coordinate values in increasing order starting
at zero. This fixed ordering is used for grading all the matrices in our computation.
Let $X,Y,Z$ be the resulting coordinate maxima and put
$L=\{0,\ldots,X\}\times\{0,\ldots,Y\}\times\{0,\ldots,Z\}$. We will use the labels $x$, $y$ and $z$ to denote $x_1$, $x_2$ and $x_3$, respectively. Denote by $g^1\vee\cdots \vee g^{k}$, $k\in \N$, the grade  $(\max\{g^1_x,\cdots,g^k_x\},\max\{g^1_y,\cdots,g^k_y\}, \max\{g^1_z,\cdots,g^k_z\})$
called the \emph{join} of $g^1,\cdots,g^k$.
Let $J\subseteq L$ be the
joins of two or three incomparable grades of $G$.
As already noted in~\cite{FKR23,lensickwright},
it is sufficient to traverse the grades in $G\cup J$ and perform necessary reductions for computing
kernels and images. Notice that no input column has their grade in $J\setminus G$. Yet at these join grades columns from lower grades can still be reduced against one another.

Recall that our goal is to satisfy the condition of Proposition~\ref{prop:valid-reduction} 
for every visited grade.
We could achieve it by initializing $R$ with $\M$ at every grade $g$ 
and reducing it with {\sc Reduce}$(R,g)$. 

\cancel{This is because $g'=(0,0,0)$
satisfies the condition of Proposition~\ref{prop:valid-reduction}
for the matrix $R=\M$ at every grade $g$.
}

{\sc NaiveReduce}$(\M)$
\begin{itemize}
    \item[] ~~For all grades $g\in G\cup J$ do
       $\{$copy $\M_{\leq g}$ to a matrix $R$; {\sc Reduce}$(R,g)\}$
\end{itemize}

\begin{figure}[H]
\centerline{\includegraphics[width=\textwidth]{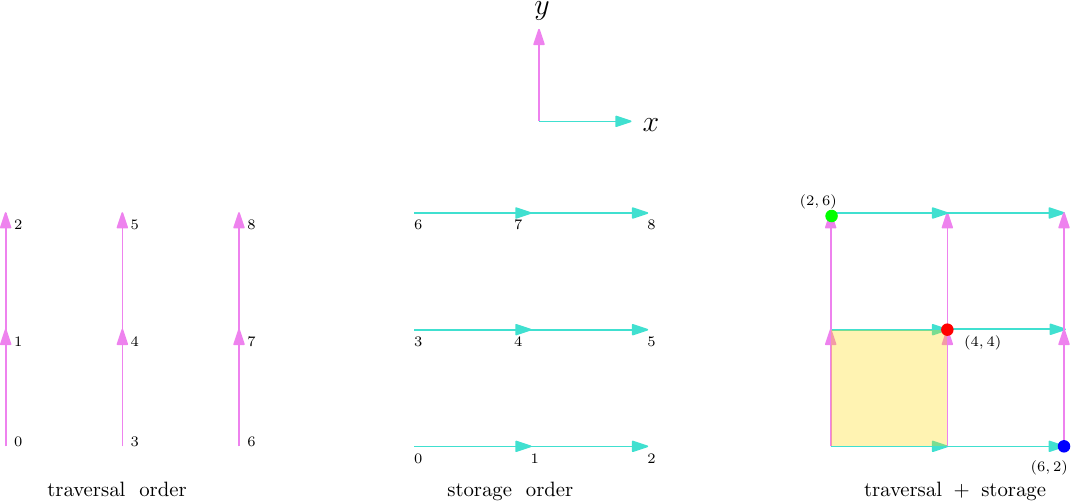}}
\caption{Traversal (left) and Storage (middle) orders. On the right, the two orders are superimposed;  three grades
with order pairs (traversal,storage) are shown. When traversal reaches the red point $(4,4)$, the blue point $(6,2)$ is not yet visited and the green point $(2,6)$ has a larger storage order. So, only the columns from the downset of the red point are used for reduction.
}
\label{fig:lineorders}
\end{figure}

However, this grade-wise local reduction is inefficient because
(i) submatrices of $\M$ are copied repeatedly over each grade, and (ii) many of the same reductions are performed multiple times over different grades unnecessarily. Instead, if we make the grade-wise reductions globally aware, that is, if we take advantage of the previous reductions at grades traversed earlier, we can save on the total cost of the reductions. 
In 2-parameter, the cost saving is achieved by
Lesnick-Wright algorithm which traverses the grades 
in a lexicographic order
(equivalent to $\leq_{xy}$-order in Definition~\ref{def:lexicographic}) and
orders the columns of $\M$ in a co-lexicographic order
(equivalent to $\leq_{yx}$-order in Definition~\ref{def:lexicographic}). 
These two orders in $2$-parameter case align in
such a way that when the algorithm arrives at a grade $g$, each column $R^j$
with grades $\gr(j) \leq g$ is reduced only with the columns $R^{j'}$ 
where $\gr(j')\leq g$; see Figure~\ref{fig:lineorders}. More specifically, the algorithm maintains the
invariant that every column of the current matrix $R$ is already either $(\mathcal M,g^{x-})$-reduced
for $g^{x-}=(g_x-1,g_y)$ or $(\mathcal M,g^{y-})$-reduced for $g^{y-}=(g_x,g_y-1)$ when the algorithm
arrives at $g$.
Thus, according to Proposition~\ref{prop:valid-reduction},
the reduction {\sc Reduce}$(R,g)$ at the grade $g$ 
can proceed with the current columns. Furthermore,
column reductions require far fewer column additions because many of them
are already $(\M,g)$-reduced.

\section{Efficient reduction of a trigraded matrix}
One main difficulty to extend the Lesnick-Wright $2$-parameter reduction strategy to $3$-parameter stems from the
conflicting reduction results that ensue from the storage and traversal order of the columns.
\cancel{
For $2$-parameter, Lesnick and Wright showed two orders that avoid this conflict.
Specifically, they use lexicographic order ($\leq_{xy}$ in Definition~\ref{def:lexicographic}) for traversal
and colexicographic order ($\leq_{yx}$) for storage. \shubhankar{This line is not correct. Columns can be ($\M,g'$)-reduced where $g'\leq g$} With this choice, when we traverse
a grade $g$, all columns at its downset are $(\M,g)$-reduced and thus the algorithm can proceed
with the current state of the reduced matrix, see Figure~\ref{fig:lineorders} for an illustration.
}

\begin{figure}[H]
\centerline{\includegraphics[width=0.7\textwidth]{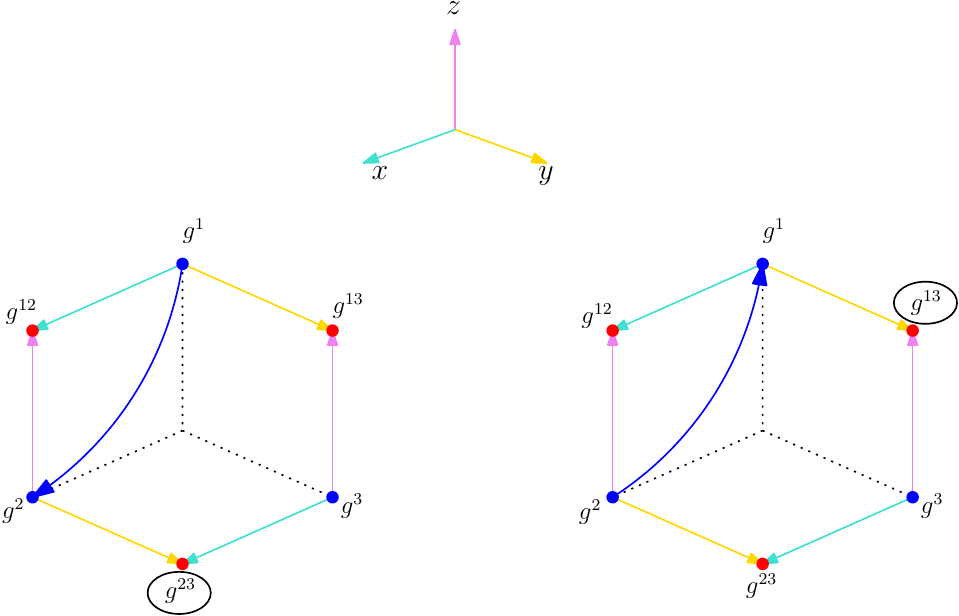}}
\caption{Conflict in reductions because of incompatibility of storage and traversal orders. 
}
\label{fig:conflict}
\end{figure}
Unfortunately, this conflict in reduction cannot be avoided by carefully crafting the
two orders. 
Consider the example illustrated in Figure~\ref{fig:conflict}. 
There are three incomparable grades $g^1$, $g^2$, and $g^3$. Their $2$-joins namely $g^{12}=g^1\vee g^2$,
$g^{23}=g^2\vee g^3$, and $g^{13}=g^3\vee g^1$ are also mutually incomparable. By symmetry we can assume without loss of generality that $g^{12}<g^{13}<g^{23}$ is the traversal order of the $2$-joins.
For the grades $g^1$, $g^2$, and $g^3$ there can be $3!=6$ possible storage orders. We observe that no matter which storage order we choose there will be a conflict in the reduction. We illustrate two cases of these conflicts in
Figure~\ref{fig:conflict} and the other four are similar. When we visit $g^{12}$, (i) columns of $g^1$ may reduce 
the columns of $g^2$ if $g^1 <g^2$ in the storage order, or (ii) columns of $g^2$ may reduce the
columns of $g^1$ if $g^2<g^1$ in the storage order. In case (i), when we visit $g^{23}$, the columns
of $g^{2}$ are reduced by $g^1$ but since $g^1$ is not in the downset of $g^{23}$ we cannot use Proposition \ref{prop:valid-reduction} (Figure~\ref{fig:conflict}(left)). Similarly, in case (ii) we get a conflict when we visit $g^{13}$ (Figure~\ref{fig:conflict}(right)).

One of our main contributions is to show that this conflict can be resolved using a helper matrix $M$
along with a working matrix $R$ that gets reduced at every grade. The matrix $M$ remembers reductions
from the past and supplies $R$ with columns that may not be completely reduced but are reduced
at a greater level; see section~\ref{sec:trident}. As in $2$-parameter,
we use two orders based on the following general definition
of lexicographic order.

\begin{definition}\label{def:lexicographic}
    Let $(\alpha_1, \alpha_2, \alpha_3)$ be a permutation of $(x,y,z)$ then $\leq_{\alpha_1\alpha_2\alpha_3}$-order on $\mathbb{N}^3$ is a linear extension of the product
    order $\leq_{\N^3}$ (written simply $\leq$) on $\mathbb{N}^3:$
    \[
g \leq_{\alpha_1\alpha_2\alpha_3} g' \text{ if and only if}
\begin{cases}
    g_{\alpha_1}<g'_{\alpha_1} \;\text{or}\; \\
g_{\alpha_1}=g'_{\alpha_1} \text{ and } g_{\alpha_2}<g'_{\alpha_2} \;\text{or}\; \\
g_{\alpha_1}=g'_{\alpha_1},\;g_{\alpha_2}=g'_{\alpha_2},\;g_{\alpha_3}\leq g'_{\alpha_3}.
\end{cases}
\] 
\end{definition}

\begin{figure}[H]
\centerline{\includegraphics[width=\textwidth]{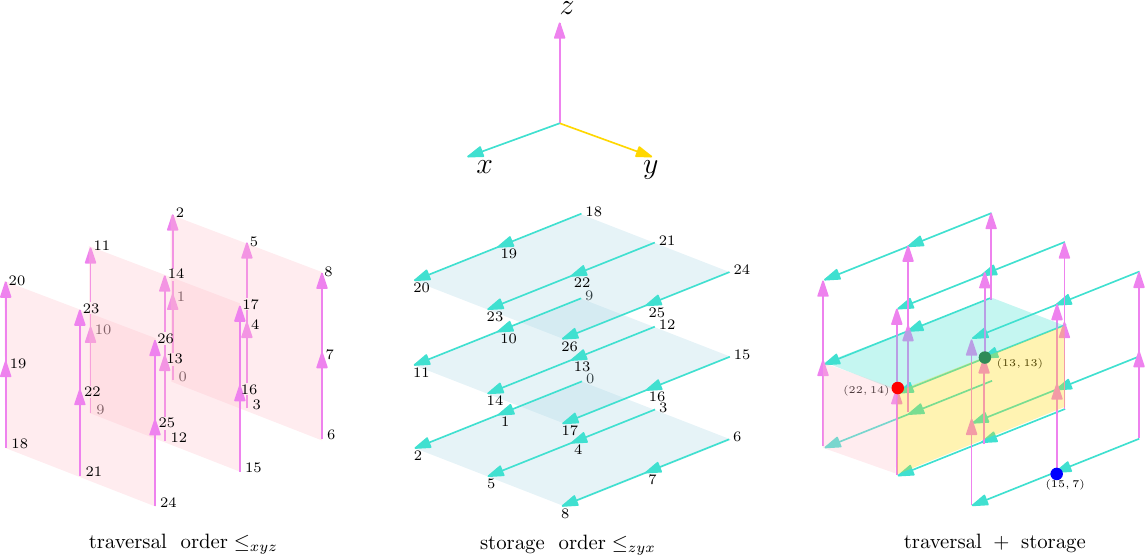}}
\caption{On the right, three grades are shown: red ($22,14$), green ($13$,$13$), blue ($15$,$7$). 
To appreciate the difficulty in $3$-parameter, consider the red point.
The point ($13$,$13$) is in its downset whose columns may have
been reduced with columns at the point ($15$,$7$) which is not in its downset.}
\label{fig:plane-orders}
\end{figure}

We use two orders on $\N^3$, namely, $\leq_{xyz}$ to traverse the grades
and $\leq_{zyx}$ to store the columns in matrices that we work with (see Figure~\ref{fig:plane-orders}). Applying
definition~\ref{def:lexicographic} to $2$-parameter,
the traversal and storage orders used in~\cite{lensickwright} simply become
$\leq_{xy}$ and $\leq_{yx}$.

In all routines described in section~\ref{sec:overview}, 
our goal is to keep reducing a given trigraded matrix $\M$ as we traverse the grades
in the $\leq_{xyz}$-order. Specifically, initializing a matrix $R$ with the input matrix $\M$, we keep reducing $R$ so that after processing a grade $g$, we have the columns of $R_{\leq g}$ as $(\M,g)$-reduced.

\subsection{A plane-by-plane reduction}

A straightforward adaptation of the $2$-parameter traversal would be to consider
a $\leq_{xyz}$ traversal order traversing
each $x$-plane ($x=constant$) in $\leq_{yz}$-order and reducing the input matrix afresh. We have the grid $L=\{0,\dots, X\} \times\{0,\dots,Y\}\times\{0,\dots,Z\}$ as defined before.

{\sc PlaneReduce}$(\M)$
\begin{itemize}
    \item[] for $c:=0 \mbox { to } X$ do
    \begin{itemize}
        \item [] Copy $\M$ to $R$; for every $g \in L$ such that $ g_x=c$ in $\leq_{xyz}$-order {\sc Reduce}$(R,g)$
    \end{itemize}
\end{itemize}

\begin{figure}[H]
\centerline{\includegraphics[width=0.6\textwidth]{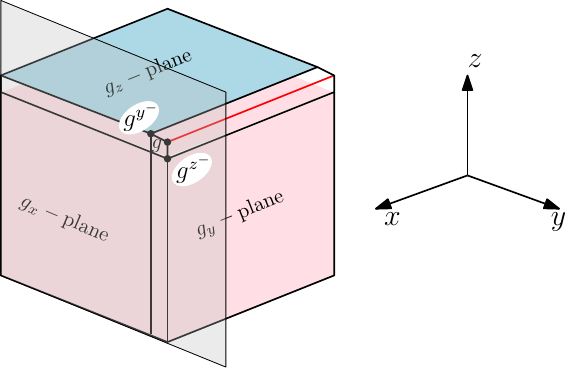}}
\caption{$(\M,g^{z-})$-reduced columns in $R$ are colored pink; $(\M,g^{y-})$-reduced columns in $R$
are colored blue; The columns in red line are the original columns from $\M$.
}
\label{fig:DominationType}
\end{figure}

The algorithm copies columns from $\M$ once per $x$-plane. For grades
within a $x$-plane, it uses columns that are already reduced appropriately. For a grade $g$, let us categorize the columns $R^j$ into three categories named after their stage of reduction: 
\begin{enumerate}
    \item Completely Reduced $\CR(g)=\{j\ |\  \gr_z(j)<g_z\ \textit{and } \gr(j)\leq g\}$ (Pink Space,Figure~\ref{fig:DominationType})
    \item Greatly Reduced $\GR(g)=\{j\ |\  \gr_z(j)=g_z,\  \gr_y(j)<g_y\ \textit{and } \gr(j)\leq g\}$ (Blue Plane)
    \item Non-Reduced $\NR(g)=\{j\ |\  \gr_z(j)=g_z,\  \gr_y(j)=g_y\ \textit{and } \gr(j)\leq g\}$ (Red Line)
\end{enumerate}
At grade $g$, the algorithm only reduces columns $j \in \GR(g)\cup \NR(g)$ because when we arrive at grade $g$, columns in $\CR(g)$ are already $(\M,g)$-reduced. Conveniently, we also refer to them as CR-, GR-, and NR-columns omitting
the argument $g$. Correctness of {\sc PlaneReduce} follows from the invariants tabled below:

\cancel{
In particular, for a grade $g$, the \tamal{algorithm only reduces the columns $R^j$ where $\gr(j)\leq g$ and $\gr_z(j)=g_z$ (blue columns in the $g_z$-plane
in Figure~\ref{fig:DominationType}).
All other columns $R^j$ with $\gr_z(j)<g_z$ are already $(\M,g)$-reduced (pink columns in Figure~\ref{fig:DominationType}).} This observation follows
from the Proposition below.
}
\begin{table}[H]
\centering
\small
\renewcommand{\arraystretch}{1.25}
\begin{tabular}{@{}l l l@{}}
\toprule
\multicolumn{3}{c}{Plane Reduction Invariant at $g$}\\
\textbf{Invariant stage} & \textbf{Condition} & \textbf{Reduced state} \\
\midrule
\multirow{3}{*}{Invariant at arrival}
  & $j\in \CR(g)$
  & $R^j$ is $(\M,g^{z-})$-reduced, where $g^{z-}=(g_x,g_y,g_z-1)$ \\
  & $j\in \GR(g)$
  & $R^j$ is $(\M,g^{y-})$-reduced, where $g^{y-}=(g_x,g_y-1,g_z)$ \\
  & $j\in \NR(g)$
  & $R^j=\M^j$ \\
\midrule
Invariant at completion
  & $\gr(j)\leq g$ & $R^j$ is $(\M,g)$-reduced \\
\bottomrule
\end{tabular}
\label{tab:Planeredinv}
\end{table}

If any of  the sets $\CR, \GR, \NR$ is empty then the associated invariant is trivially satisfied.
\begin{proposition}
   {\sc PlaneReduce} maintains the Plane Reduction Invariant and thereby all the columns in $R_{\leq g}$ are $(\M,g)$-reduced when it completes processing the grade $g$.
\label{prop:partially-reduced}
\end{proposition}

\begin{proof}
We proceed by induction on the traversal order of $L$.
At the initial grade, the column sets $\CR$ and $\GR$ are empty, while the set $\NR$
contains only columns whose grade equals the initial grade.
These columns admit no reductions at the preceding grades,
so the invariants at arrival hold. Furthermore, after we are done processing the grade, the invariant at completion also holds.

Now let $g$ be a subsequent grade, and suppose that the
plane reduction invariants hold at every previously
processed grade. We first 
establish the three invariants at arrival at grade $g$.

For the first invariant, let $j\in\CR(g)$ and hence
$\gr(j)\leq g^{z-}$. If $g^{z-}$ is traversed, it immediately
precedes $g$, and the invariant at completion of grade $g^{z-}$
implies that $R^j$ is $(\M,g^{z-})$-reduced. If $g^{z-}$
is omitted from the traversal, the same conclusion holds
because no reductions were required at $g^{z-}$. Thus the first invariant at arrival for grade $g$ holds.

For the second invariant, let $j\in\GR(g)$ and hence
$\gr(j)\leq g^{y-}$. If $g^{y-}$ is traversed, the
invariant at completion for that grade implies that $R^j$ is
$(\M,g^{y-})$-reduced. A column can be modified only at a
grade whose $z$-coordinate equals that of the column.
By the traversal order, no grade strictly between
$g^{y-}$ and $g$ has the $z$-coordinate required to modify
a column in $\GR(g)$. Hence $R^j$ remains
$(\M,g^{y-})$-reduced upon arrival at $g$. If $g^{y-}$
is omitted, the same conclusion holds
because no reductions were required at $g^{y-}$. Thus the second invariant at arrival for grade $g$ holds.

The third invariant holds trivially as the matrix $M$ is never changed.

It remains to establish the invariant at completion of grade $g$.
Starting from the three invariants at arrival, the algorithm
processes the columns in $\GR(g)$ and $\NR(g)$. Together
with the reduction state of the columns in $\CR(g)$ and Proposition \ref{prop:valid-reduction},
these operations ensure that every column $R^j$ in
$R_{\leq g}$ is $(\M,g)$-reduced.

Thus, the plane reduction invariants hold at $g$.
The result follows by induction.
\end{proof}
\cancel{On the arrival of the algorithm {\sc PlaneReduce} at grade $g$, the columns in $R_{\leq g}$ can be classified into three types according to their
stages of reductions as dictated by Proposition~\ref{prop:partially-reduced}: (Condition(i)) \emph{Completely Reduced} CR-columns $\CR(g)=\{R^j \,|\,\gr_z(j)< g_z\}$; these columns are already $(\M,g)$-reduced, (Condition(ii)) \tamal{\emph{Greatly Reduced} GR-columns $\GR(g)=\{R^j\,|\,\gr_y(j)< g_y \mbox{ and } \gr_z(j)=g_z\}$; these columns are already reduced at advanced level,} but they need to be further reduced and (Condition(iii))
\emph{Non-Reduced} NR-columns $\NR(g)=\{R^j \,|\, \gr_y(j)=g_y,\ \gr_z(j)=g_z \mbox{ and }
\gr_x(j)\leq g_x\}$; these columns from $\M$ have not been reduced at all.
Since the algorithm initializes $R$ with $\M$ for every $x$-plane, it keeps
no memory of the reductions performed during traversal of earlier $x$-planes.
}
To take advantage of the reductions taking place at earlier $x$-planes,
we could have continued with the reduced $R$ rather than initializing it with
$\M$ before traversing every $x$-plane. But, we face a difficulty.
When we arrive at a grade $g$ in the $x$-plane given by $x=g_x$, 
some of the columns of $R_{\leq g}$ that are in the earlier $x$-plane, $x=g_x-1$, may have been reduced with columns at grades $g'$ where $g' \not \leq g$; see Figure~\ref{fig:plane-orders}. These columns of $R$ violate Proposition~\ref{prop:valid-reduction} 
and thus cannot be used to make the necessary columns of
$R$ $(\M,g)$-reduced.

\subsection{{\sc Trident}: an efficient traversal with memorized reductions}
\label{sec:trident}
We overcome the above difficulty by memorizing some of the past reductions of $R$ which is 
maintained at an advanced level of reduction over the $x$-planes in a separate matrix; call it $M$. We 
initialize $R$ with empty columns (treated as zero columns) at the beginning of traversing a $x$-plane
and populate its NR-columns with the columns from $M$ as we go along.
Effectively, when we arrive at $g$, $\NR$-columns are empty and
when we finish processing $g$, these columns are populated from $M$.
These columns are no more coming from original $\M$ but are already reduced over the previous
$x$-planes. To signify this change, from now on, we name the $\NR$-columns as 
\emph{partially reduced} $\PR$-columns.

\begin{figure}[H]
\centerline{\includegraphics[width=0.9\textwidth]{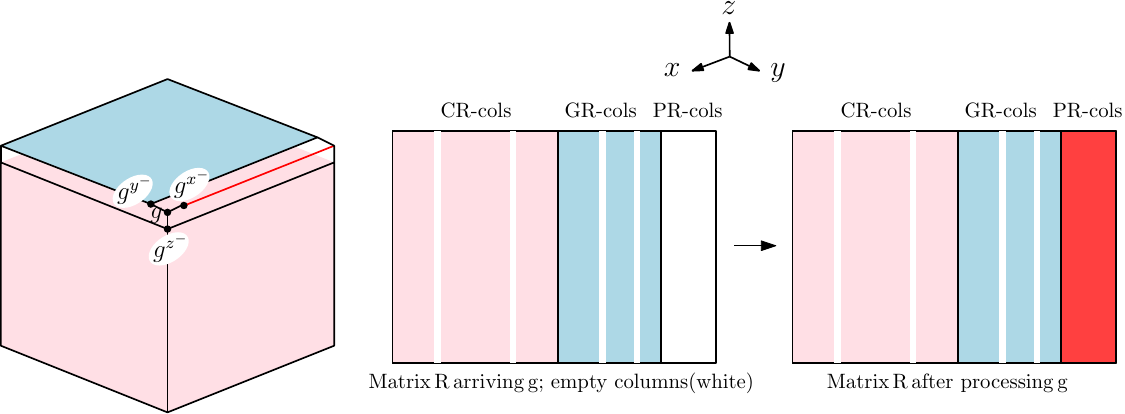}}
\caption{Layout of $\CR$-,$\GR$-,$\PR$-columns and their changes (refer to Reduction Invariant Table)
}
\label{fig:ReduceType}
\end{figure}

The matrix $M$ acts as a helper matrix which carries reductions across $x$-planes, while $R$ is rebuilt for each plane. At grade \(g\), Trident first reduces the GR-columns in \(R\). It then reduces each PR-column \(M^j\) using the available columns of \(R\) and copies the result into \(R^j\). Further reductions of \(R^j\) within the plane are stored only in \(R\). The updated \(M^j\) is carried forward to the next \(x\)-plane.

For our traversal starting with empty $R$, we need to enlarge the set $G$ by including $(c,0,0) \ \forall c\in \{0,\dots,X\}$ and recomputing $J$ from this enlarged set. This guarantees that $x$-plane projections of grades at which a column is present are included in $J$, which ensures that $R$ is populated correctly. When we arrive at a grade $g$, the columns in $\CR(g)$ are already completely reduced. So, first we reduce the columns in $\GR(g)$ which require
only the columns in $\CR(g)$ that are completely reduced. Next,
for the columns in $\PR(g)$, first we reduce each corresponding
column $M^j$ with the already reduced CR- and GR-columns of $R$ and then
copy them to column $R^j$ (see Figure~\ref{fig:ReduceType}).

We already indicated that the PR-columns of $M$ need to be reduced with the already reduced columns of $R$. This requires a routine that takes a column $D^j$ of a matrix $D\in \{R,M\}$ and reduces it using the columns of $R$. {\sc ReduceColumn} below implements this reduction which uses left-to-right column additions as in the standard persistence algorithm. It is well known that this reduction benefits from
maintaining a map from the pivot rows to the columns for the matrix being reduced. In the pseudocode below, optional steps involving the auxiliary matrix \(V\) appear in blue within square brackets.


For a trigraded matrix $D\in \{R,M\}$, we define $\pivD: \Row_D \rightarrow \Col_D$ for each row $r$ algorithmically: $\pivD(r)$ is initialized to $-1$ and is set as $j$ when $j=\mathrm{argmin}_{i} (\lowD(i)=r)$ exists and column $D^j$ has been visited by the algorithm. 

\begin{algorithm}[H]
\caption{\textsc{ReduceColumn}$(D, j)$}
\label{alg:reduce-column-basic}
\DontPrintSemicolon
\While{$D^j \neq \emptyset$ \textbf{and} $ \pivR(\lowD(j))\ne -1$ \textbf{and} $\pivR(\lowD(j))<j$}{
 $i\leftarrow\pivR(\lowD(j))$; $D^j \gets D^j + R^i$; \textcolor{blue}{$[V_D^j \gets V_D^j+V_R^i]$}\;
}
\If{$D^j \neq \emptyset$}{
  $\pivR(\lowD(j)) \gets j$\;
}
\end{algorithm}

Now, we present a pseudo-code of our main routine {\sc Trident}. All column loops iterate in increasing storage-order.

\begin{algorithm}[H]
\caption{{\sc Trident}$(\M)$}
\label{alg:trident}
\DontPrintSemicolon

$M \gets \M$; {\color{blue}$[V_M \gets I_{|\Col_M| \times |\Col_M|}]$}\;
\For{$x \gets 0$ \KwTo $X$}{
  Initialize $R$ {\color{blue}[and $V_R$]} as empty matrices and set $\pivR(r) \gets -1$ for all $r\in \Row_R$\;
  \ForEach{$g \in G \cup J$ with $g_x = x$ in $\le_{xyz}$ order}{
    \ForEach{$j$ such that $j \in \GR(g)$}{
      \textsc{ReduceColumn}$(R, j)$\nllabel{line:trident-reduce-r}\;
    }
    \ForEach{$j$ such that $j \in \PR(g)$}{
      \textsc{ReduceColumn}$(M, j)$\nllabel{line:trident-reduce-m}\;
      $R^j \gets M^j$; \textcolor{blue}{[$V_R^j \gets V_M^j$]}\nllabel{line:trident-copy}\;
    }
  }
}
\end{algorithm}
{\bf Output}: For Image computation we capture non-empty columns $M^j$ after line~\ref{line:trident-reduce-m} whenever $\gr(j)=g$. For Kernel computation we capture $V_R^j$ columns with grade $g$ after lines~\ref{line:trident-reduce-r} and~\ref{line:trident-copy} whenever $R^j=0$ and \{$\texttt{tag}[j]= \tt{null}$ or incomparable to $g$\} (see section~\ref{sec:tag}).

The action of {\sc Trident} can be summarized below where we manipulate $\pivR$.
Suppose we are at the column $j$, with $\lowR(j)=r$ and $\pivR(r)=i$ then we do the steps mentioned in the table until there is no pivot collision or column $j$ becomes empty.

\begin{table}[H]
\centering
\small
\renewcommand{\arraystretch}{1.25}
\begin{tabular}{@{}l l@{}}
\toprule
\textbf{Condition} & \textbf{Action} \\
\midrule
$i = -1$ or $i = j$
  & Set $\pivR(r) = j$ \\
$i < j$ 
  & $R^j \gets R^j + R^i$ if $j\in \GR(g)$, $M^j \gets M^j + R^i$ if $j\in \PR(g)$ \\
$i > j$ 
  & Set $\pivR(r) = j$  \\
\bottomrule
\end{tabular}
\label{tab:piv}
\end{table}

The correctness of {\sc Trident} follows from the 
 \emph{Reduction invariant} at completion. 

\begin{table}[H]
\centering
\small
\renewcommand{\arraystretch}{1.25}
\begin{tabular}{@{}l l l@{}}
\toprule
\multicolumn{3}{c}{Reduction Invariant at $g$}\\
\textbf{Invariant stage} & \textbf{Condition} & \textbf{Reduced state} \\
\midrule
\multirow{3}{*}{Invariant at arrival}
  & $j\in \CR(g)$
  & $R^j$ is $(\M,g^{z-})$-reduced, where $g^{z-}=(g_x,g_y,g_z-1)$ \\
  & $j\in \GR(g)$
  & $R^j$ is $(\M,g^{y-})$-reduced, where $g^{y-}=(g_x,g_y-1,g_z)$ \\
  & $j\in \PR(g)$
  & $M^j$ is $(\M,g^{x-})$-reduced, where $g^{x-}=(g_x-1,g_y,g_z)$ \\
\midrule
Invariant at completion
  & $\gr(j)\leq g$ & $R^j$ is $(\M,g)$-reduced \\
\bottomrule
\end{tabular}
\label{tab:redinv}
\end{table}

\cancel{
\begin{itemize}
    \item [(I)] Let $R^j$ be a column with $\gr(j)\in \Down{g}$.
    (i) If $j\in \CR(g)$ then $R^j$ 
    is already $(\M,g^{y-})$-reduced where 
    $g^{y-}=(g_x, g_y-1, g_z)$;
    (ii) If $j\in \PR(g)$, then $R^j$ 
    is already $(\M,g^{x-})$-reduced where $g^{x-}=(g_x-1, g_y, g_z)$, 
    \item[(II)] If $j \in \NR(g)$ then $M^j$ is $(\M,g^{z-})$-reduced
    where $g^{z-}=(g_x,g_y, g_z-1)$.
\end{itemize}
In analogy to {\sc TReduce2}, we call the columns in invariant (I.i) CR-columns $\CR(g)$, in invariant (I.ii) PR-columns $\PR(g)$, and in invariant (II) NR-columns $\NR(g)$ of $R$ and proof of Proposition~\ref{prop:trident} justifies these namings.
}

\begin{proposition}
{\sc Trident} maintains the \emph{Reduction invariant} and thereby all columns of $R_{\le g}$ become
     $(\M,g)$-reduced when it completes processing grade $g$.
\label{prop:invariants}
\end{proposition}
\begin{proof}
The proof is very similar to the proof of Proposition~\ref{prop:partially-reduced} and we 
repeat some of the arguments for completeness.

We proceed by induction on the traversal order of $G\cup J$. In Proposition~\ref{prop:partially-reduced} we inducted over the grid $L$. We expanded the set $G$ by including all the points of the form $(c,0,0)$ where $c\in\{0,\dots,X\}$. This made sure that the sets $\GR$ and $\PR$ are non-empty and up for reduction only for grades in the set $G\cup J$. Hence, we can induct over $G \cup J$.

At the initial grade, the sets $\CR$ and $\GR$ are empty, while the set $\PR$
contains only columns whose grade equals the initial grade.
These columns admit no reductions at the preceding grades,
so the invariants at arrival hold. Furthermore, after we are done processing the grade, the invariant at completion also holds.

Now let $g$ be a subsequent grade, and suppose that the
reduction invariants hold at every previously
processed grade. We first 
establish the three
invariants at arrival for grade $g$.

For the first invariant, let $j\in\CR(g)$. Then
$\gr(j)\leq g^{z-}$. If $g^{z-}$ is traversed, it immediately
precedes $g$, and the invariant at completion of grade $g^{z-}$
implies that $R^j$ is $(\M,g^{z-})$-reduced. If $g^{z-}$
is omitted from the traversal, the same conclusion holds
because no reductions were required at $g^{z-}$. Thus the first invariant at arrival for grade $g$ holds.

For the second invariant, let $j\in\GR(g)$. Then
$\gr(j)\leq g^{y-}$. If $g^{y-}$ is traversed, the
invariant at completion for that grade implies that $R^j$ is
$(\M,g^{y-})$-reduced. A column can be modified only at a
grade whose $z$-coordinate equals that of the column.
By the traversal order, no grade strictly between
$g^{y-}$ and $g$ has the $z$-coordinate required to modify
a column in $\GR(g)$. Hence $R^j$ remains
$(\M,g^{y-})$-reduced upon arrival at $g$. If $g^{y-}$
is omitted, the same conclusion holds
because no reductions were required at $g^{y-}$. Thus the second invariant at arrival for grade $g$ holds.

For the third invariant, let $j\in\PR(g)$. If $g^{x-}$
is traversed, the algorithm's update rules ensure that
$M^j$ is $(\M,g^{x-})$-reduced after processing $g^{x-}$.
No grade strictly between $g^{x-}$ and $g$ in the traversal
order modifies these columns. Consequently, $M^j$ is still
$(\M,g^{x-})$-reduced upon arrival at $g$. If $g^{x-}$
is omitted, the same conclusion holds
because no reductions were required at $g^{x-}$. Thus the third invariant at arrival for grade $g$ holds.

It remains to establish the invariant at completion for grade $g$.
Starting from the invariants at arrival for grade $g$, the algorithm
processes the columns in $\GR(g)$ and $\PR(g)$. Together
with the reduction state of the columns in $\CR(g)$, and Proposition \ref{prop:valid-reduction}
these operations ensure that every column $R^j$ in
$R_{\leq g}$ is $(\M,g)$-reduced.

Thus, the reduction invariants hold at $g$.
The result follows by induction.
\end{proof}

\subsection{Identifying correct kernel elements}
\label{sec:tag}
Some routines calling {\sc Trident} need to compute kernels of the input matrix. We detail
how we do it efficiently, which also gives an upper bound on the size of the kernel.
Suppose that we are currently at grade $g$ in {\sc Trident} with an auxiliary matrix (as in {\sc KerGen}). During the auxiliary reduction let $R^j$ be a column with $\gr(j) \leq g$, which is zeroed out. This corresponds to a valid kernel element only if the column $R^j$ was not zeroed out previously while at a grade in the downset of $g$. Said otherwise,
the zeroed out column $R^j$ contributes a new kernel element only if all grades where
it had been zeroed out previously are
incomparable to $g$ or it had not been zeroed out previously at all.

To implement the above, we introduce a variable $\texttt{tag}$ for each column $R^j$ initialized with a {\tt null} pointer. It tracks the last traversed grade at which $R^j$ became zero and contributed a kernel element. When $R^j$ is zeroed out at $g$, we identify a new kernel element if and only if:
\begin{itemize}
    \item $R^j$ has never been zeroed out before ($\texttt{tag}[j]= \tt{null} $), or
    \item $R^j$ is reduced to zero at $g$ where $g$ and $\texttt{tag}[j]$ are incomparable. 
\end{itemize}

We argue that tagging with the last grade at which $R^j$ contributed a kernel element is sufficient and we do not need to store the entire set of grades where $R^j$ was zeroed out. Recall that we reduce only GR- and PR-columns $R^j$ at a grade $g$, that is, only columns
$R^j$ with $\gr_z(j)=g_z$. Suppose that such a column $R^j$ has contributed a kernel element 
previously at a grade $g'$ incomparable to $g$. Then, being a GR- or PR-column every time it is reduced, it has to satisfy $g'_z=\gr_z(j)=g_z$. Also, as we traverse the $x$-planes in increasing order of $x$,
we have $g_x\geq g'_x$. Then, $g'$ can be incomparable to $g$ only if $g_y<g_y'$. So, successive updates of the $\texttt{tag}$ variable of a column monotonically decrease the grade's $y$-coordinate. This means
that if $g$ is incomparable to the last grade where $R^j$ contributed a kernel element, it is also
incomparable to all grades where $R^j$ contributed a kernel element justifying our check.

As a consequence of the above analysis we obtain the following upper bound on the number of kernel elements:
\begin{proposition}
    An $m\times n$ trigraded matrix can generate $O(n^2)$ kernel elements.
    \label{prop:kernel-size}
\end{proposition}
\begin{proof}
It follows from the discussion on computing kernel elements that every column of the input
    trigraded matrix can contribute at most $O(n)$ kernel elements because 
    the $y$-coordinate $g_y$ of the grade $g$ where the column emits a kernel element strictly
    decreases between successive emissions.
    Thus, $O(n)$ distinct $y$-coordinates allow each of the $O(n)$ columns to contribute $O(n)$ kernel
    elements leading to the claimed $O(n^2)$ bound in total.
\end{proof}

\section{Time and space complexity analysis}
We now analyze the time and space complexity of {\sc Trident} and {\sc Trideb}.

\begin{proposition}
    {\sc Trident} reduces an $m\times n$ matrix in $O(m^2n^2+n^3\log n)$ time and $O(mn+n^2)$ space. 
    \label{prop:TridentTime}
\end{proposition}
\begin{proof}
Observe that {\sc Trident} iterates over $X=O(n)$ $x$-planes. In each $x$-plane it reduces both
 matrices $M$ and $R$. The dimensions of $M$ and $R$ remain $m\times n$ throughout though
 $R$ starts with empty columns for each $x$-plane 
 which get filled up as the traversal moves through the grades in that $x$-plane.
 At each such grade, if a column of $M$ or $R$ is reduced, its
 pivot row moves up by at least one index. So, the total number of column reductions
 is bounded by the total number of moves of the pivot rows over all columns in $M$ and $R$.
 Since pivots move up monotonically, this number cannot be more than $O(mn)$. Each column
 reduction takes at most $O(m)$ time and hence total cost of column reduction per $x$-plane
 is $O(m^2n)$. The sorting of $O(n^2)$ grades for traversal 
 takes $O(n^2\log n)$ time per $x$-plane. Accounting for all $x$-planes, 
 we get the claimed time complexity of $O(m^2n^2+n^3\log n)$.

 The space complexity of $O(mn+n^2)$ follows from the storage size of $O(mn)$ for matrices $M$ and $R$
 and $O(n^2)$ grades to be visited per $x$-plane. This plane-wise space bound also holds globally
 because each plane can reuse space allocated for previous planes. 
 Notice that, the space complexity also varies depending on for which output {\sc Trident} is used.
 For kernel computation, each of the $O(n^2)$ kernel elements consists of $O(n)$ entries, thus needing
 $O(n^3)$ space in total. For image computation, this bound remains $O(n^2)$ because there can be only $O(n)$ generators for the image.
\end{proof}

We now show a bound on the subroutine {\sc Pres} in Proposition~\ref{prop:Trideb-time} with the 
help of Propositions~\ref{cl:one-matrix-reduce}, \ref{cl:reduce-kernel-generators}, \ref{cl:varphi-complexity}:

 \begin{proposition}
        If {\sc Trident} is called with auxiliary matrix on $K$, no operation is performed on matrix $R$.
     \label{cl:one-matrix-reduce}
    \end{proposition}
    \begin{proof}
    Fix a column
    $K^j$ born at $\gr(j)$ and consider any $x$-plane for $x\geq \gr_x(j)$. Denoting
    $\low_K(j)$ at the grade $g$ as $\low_{g}(j)$, we claim that
    $$
    \low_{(x,\gr_y(j),\gr_z(j))}(j)=\low_{(x,y,\gr_z(j))}(j) \mbox{ for any } y\geq \gr_y(j)
    $$
    including when the column is reduced zero. If this holds, then we can see that the only reductions performed in the algorithm are along the red line (Figure~\ref{fig:ReduceType}), i.e., in $M$ (initialized as ${\mathcal M}:=K)$. No operation is performed in the matrix $R$.
    
    To see it, project the columns of $K$ onto the $\gr_z(j)$-plane. This means that we consider only the row entries of matrix $K$ that have the $z$-coordinate of their birth grade equal to $\gr_z(j)$. The $K$-columns born below the $\gr_z(j)$-plane
    become zero. Columns $K^i$ born at $\gr_z(j)$-plane that are to the left of $K^j$ in $K$ have $\gr_y(i)\le \gr_y(j)$. If we perform reduction on this matrix and the pivot of $j$ is not reduced to $-1$ (or equivalently the column $j$ is not zeroed out), then
    this pivot is also the pivot of the column $j$ when reduced with the original $K$ instead of
    only considering rows with birth grade such that their $z$-coordinate is $\gr_z(j)$. This is because all the rows with birth grades that have $z$-coordinate equal to $\gr_z(j)$ lie below (in the storage order) all the rows that have $z$-coordinate less than $\gr_z(j)$.

    If this reduction of $j$ yields zero column, then reduction in original $K$ also yields
    zero column. We show this as follows:
    
    Suppose we do the normal reduction on $K$ for column $K^j$. Since $K^j$ was reduced to zero when we only considered rows that were born at grades whose $z$-coordinate was $\gr_z(j)$, we get that the pivot of $K^j$ after doing normal reduction would either be zero or a row that was born at a grade whose $z$-coordinate was less than $\gr_z(j)$. If it is the first case then we are done. Otherwise let $w$ be the reduced column. Since $w$ is a linear combination of kernel elements, it is itself a kernel element. Also, since its pivot has $z$-coordinate less than $\gr_z(j)$, it was born before we got to $\gr(j)$. So, $w$ is a linear combination of columns of $K$ with grade less than $\gr(j)$. Hence, $w$ will get reduced to $0$ by the kernel element represented by $K^j$ born at $\gr(j)$. Therefore, all actual additions for column $K^j$ happen on its persistent
    copy (maintained in the helper matrix $M$) at $(x,\gr_y(j),\gr_z(j))$. 
    \end{proof}

 \begin{proposition}
    \label{cl:reduce-kernel-generators}
    Reducing $K=[\ker d_p]$ takes at most $O(N^4)$ time.
    \end{proposition}
    \begin{proof}
    By Proposition~\ref{cl:one-matrix-reduce}, we have that to compute $\ker K$, we need to reduce only the helper matrix $M$ in {\sc Trident} as no operation is performed on the matrix $R$.
    \cancel{
    We show that a column of $K$ has at most
    $O(N)$ additions over the entire run of {\sc Trident} working on $K$. Fix a column
    $K^j$ born at $(x_i,y_j,c)$ and consider any $x$-plane for $x\geq x_i$. Denoting
    $\low_K(j)$ at the grade $(x,y,z)$ as $\low_{(x,y,z)}(j)$, we claim that
    $$
    \low_{(x,y_j,c)}(j)=\low_{(x,y,c)}(j) \mbox{ for any } y\geq y_j
    $$
    including when the column is reduced zero. To see it, consider projecting the rows of
    $K$-columns onto the $z$-plane, $z=c$ (also called $c$-plane). 
    This means a $K$-column vector $(\alpha_i)_i$ projects to
    $(\beta_i)_i$ where $\alpha_i=\beta_i$ if $C_p$-generator at the grade $\gr(i)$ is born
    in the $c$-plane and $\beta_i=0$ otherwise. Earlier $K$-columns born below the $c$-plane
    project to zero. Earlier columns born at the $c$-plane has $y\le y_j$. Thus, at the
    fixed $x$-plane increasing $y$ beyond $y_j$ does not bring any new projected column
    that can reduce the column $j$. If in the projected reduction, the pivot of
    $j$ is not reduced to $-1$ (or equivalently the column $j$ is not zeroed out), then
    this pivot is also the pivot of the column $j$ when reduced with full columns instead of
    projected columns because all rows at $z=c$ follow all other rows in those columns.

    If the projected reduction of $j$ yields zero column, then full reduction also yields
    zero column. This is because the $C_p$-generators of rest of the rows that were made zero for projection
    also make a $p$-cycle at $(x,y_j,c)$. This cycle also exists at a lower $z$-plane grade with the
    same $(x,y_j)$ where it is born. This means an earlier $K$-column reduces this cycle to zero
    at $(x,y_j,c)$. Therefore, all actual additions for column $K^j$ happens on its persistent
    copy (maintained in the helper matrix $M$) at $(x,y_j,c)$. 
    The later grades on the $x$-plane cannot affect its pivot because no
    addition to cancel this pivot happens. As $x$ increases, this persistent copy of column $K^j$
    can get its pivot only decreased.}
    This means that the total pivot additions over the entire
    reduction of $K$ is at most $|\Row_K|\times |\Col_K|=O(N)\times O(N^2)=O(N^3)$. Each such addition
    takes $O(N)$ time and hence the total time to reduce $K$ is $O(N^4)$.
    \end{proof}

    \begin{proposition}
    \label{cl:varphi-complexity}
        $[\varphi]$ is an $O(N^2)\times O(N^2)$ matrix which can be computed in $O(N^5)$ time.
    \end{proposition}
    \begin{proof}
        From the observation made in the proof of Proposition~\ref{cl:one-matrix-reduce}, 
        it follows that the auxiliary matrix $V_K$ we have while reducing $K$ has size $O(N^2)\times O(N^2)$
        because a column in $K$ can become zero only once.
        The matrix $[\varphi]$ extracted as a submatrix of $V_K$ also has dimensions
        $O(N^2)\times O(N^2)$. We analyze the time complexity to compute $V_K$. 
\cancel{
        We prove that all the  additions in $V_K$ can be performed in $O(N)$ time using sparse
    matrix representation. To claim this, we show that each column which is added to a column in $V_K$ has $O(N)$ non-zero entries.

    Let $B_c$ be the set of columns in $K$ whose $z$-coordinate of their birth grade is $c$ and are non-zero after their birth grade has been processed. We show that $|B_c|\leq N$. The grade of a column $K^j$ is equal to the join of its non-zero row grades. So, at every new $x=a$-plane the columns of $K^j$ at that plane should have a non-zero row with its grade's $x$-coordinate as $a$. If we have the rows of $K$ in $\leq_{xyz}$ order then by the If there are multiple such columns of $K$ that have the same row non-zero, then a combination of those columns will give a kernel element in a lower $x$-plane. So, one of them will be zeroed out at their birth grade. Hence, $|B_c|$ is bounded by the number of rows in $K$ which is $N$.

    If a column $K^j$ is non-zero then only columns whose grade's $z$-coordinate is $\gr_z(j)$ could have been added to it by claim \ref{cl:one-matrix-reduce}. Since we have that $|B_{\gr_z(j)}|\leq N$, we get that only $O(N)$ columns can be added to $K^j$. This means that $V_K^j$ will have $O(N)$ entries. Auxiliary columns that correspond to non-zero columns in $K$ are the only ones that are added. Hence, we get that that each column which is added to a column in $V_K$ has $O(N)$ non-zero entries.
    }
        There are $O(N^2)$ columns in $V_K$ and each can have $O(N)$ additions (because their corresponding columns in $K$ have at most $O(N)$ additions). Each addition takes $O(N^2)$ time. Hence, after computing $K$, the time complexity of computing $[\varphi]$ which is a submatrix of $V_K$ is $O(N^5)$. This
        dominates the time complexity of computing $K$ which $O(N^4)$ by Proposition~\ref{cl:reduce-kernel-generators}.
    \end{proof}

\begin{proposition}
    Given a free chain complex with an $m\times n$ matrix $d_p$ and an $n\times r$ matrix $d_{p+1}$ as
    in Eq.~\ref{eq:chain-cpx'}, {\sc Trideb} computes a presentation of the homology module induced by the complex in $O(N^5)$ time and $O(N^4)$ space where $N=m+n+r$. It computes a minimal presentation in $O(N^6)$ time and in $O(N^4)$ space.
    \label{prop:Trideb-time}
\end{proposition}

\begin{proof}
By looking at the pipeline (see Figure~\ref{fig:pipeline}), we see that for a presentation, first we need to compute $[\ker d_p]$ and $[\im d_{p+1}]$. Using {\sc Trident}, both of them can be computed in $O(N^4)$ time (Proposition~\ref{prop:TridentTime}, take $m=O(N)$). The number of columns in
    $[\ker d_p]$ is $O(N^2)$ by Proposition~\ref{prop:kernel-size} whereas the number of columns in
    $[\im d_{p+1}]$ is $O(N)$. Both have $O(N)$ rows. 

    The routine {\sc Pres} first computes a kernel of $[\ker d_p]$ to produce $[\varphi]$, which can be computed in $O(N^5)$ time using proposition~\ref{cl:varphi-complexity}.

    \begin{claim}
        Let $K=[\ker d_p]$ be already reduced. Then, the reduction of $[K\,\,\, \im d_{p+1}]$
        produces the matrix $\tilde \pi$ in $O(N^4)$ time and $O(N^3)$ space.
    \end{claim}
    \begin{proof}
        The matrix $[\im d_{p+1}]$ has dimensions $O(N)\times O(N)$. Then, its reduction
        with respect to $K$ takes $O(N^3)$ time by {\sc Trident}. This is because all columns
        of $[\im d_{p+1}]$ are zeroed out at their grades by the columns of $K$. It means
        {\sc Trident} reduces all columns of $[\im d_{p+1}]$ with the only helper matrix
        and the matrix $R$ remains zero all the time.
        We have $O(N^2)$ pivot reductions each taking at most $O(N)$ time. 
        In the auxiliary matrix which is of dimensions $O(N^2)\times O(N)$, this triggers
        $O(N^2)$ additions of columns of size $O(N^2)$. This takes at most $O(N^4)$ time.
        The space bound follows from
        the $O(N)\times O(N^2)$ dimensions of $[K\,\,\, \im d_{p+1}]$ and also of the output
        matrix $[\tilde\pi]$.
    \end{proof}
    It follows that the routine {\sc Pres} takes $O(N^5)$ time and it outputs an $O(N^2)\times O(N^2)$
    matrix thereby requiring $O(N^4)$ space as well.
    \cancel{
    an $O(N)\times O(N^2)$ matrix $\M$ as input and carries out its reduction with {\sc Trident} while
    also registering the kernel in an auxiliary matrix. By a similar argument as in the proof
    of Proposition~\ref{prop:TridentTime}, {\sc Trident} takes $O(N^2)$ time for reducing
    each column of the working matrix $R$ and the helper matrix $M$ per $x$-plane and hence 
    $O(N^4)$ time for all columns per $x$-plane. Observe that the auxiliary matrix $V$ has
    $O(N^2)$ columns and rows. 
    Observe that,
    for each column in this matrix, we add only
    $O(N)$ columns to it (because they are induced by additions in $R$). Thus, we have
    at most $O(N)\times O(N^2)=O(N^3)$ time spent on each column totaling $O(N^5)$ time for all
    columns per $x$-plane.     
    Accounting for $O(N)$
    $x$-planes, we get a time complexity of $O(N^6)$. 
    
    The space complexity is dominated by the
    output size of an auxiliary matrix which records the kernel elements. This is an
    $O(N^2)\times O(N^3)$ matrix and hence has size $O(N^5)$. The $O(N^2)$ bound for rows follows
    from the number of columns of the input matrix $\M$. The $O(N^3)$ bound for
    columns follows from applying the argument in
    the proof of Proposition~\ref{prop:kernel-size} on the 
    $O(N^2)$ columns of $\M$.
}

    For minimum presentation, we first eliminate the local pairs from
    the matrix $K'=[\tilde\pi\,\,\,\varphi]$ output by {\sc Pres} which has dimensions $O(N^2)\times O(N^2)$ because $[\varphi]$ is of dimensions $O(N^2)\times O(N^2)$ and
    $[\tilde \pi]$ is of dimensions $O(N^2)\times O(N)$. 
    We delete equal graded row-column pairs for non-zero columns one by one. Each such deletion
    requires column additions to clear out the paired row. This takes $O(N^2)\times O(N^2)=O(N^4)$ per row-column deletion and $O(N^2)\times O(N^4)=O(N^6)$ for all local pairs.

    Next, we delete more columns from $K'$ as follows. Let $j$ be a column which becomes the pivot of a set of columns of $K'$ whose
    linear combination becomes zero at the same grade as $j$. Then, we delete $j$ from $K'$.
    This is simply done by reducing $K'$ with {\sc Trident} (through {\sc ImGen} in the code).
    We analyze the time for reducing $K'$ arguing
    separately for the reduction
    of the submatrix $[\tilde \pi]$ and $[\varphi]$ and then accounting for the reduction across them. 
     \begin{claim}
       All the columns of $[\varphi]$ have distinct pivots.
       \label{claim:distinct-pivot}
   \end{claim}
   \begin{proof}
       We get the matrix $[\varphi]$ by collecting columns from the auxiliary matrix whose corresponding columns in $K$ have become zero. And since we know that we only need one matrix to compute $[\varphi]$, each such column becomes zero at most once. The pivot in the auxiliary matrix always corresponds to the column that becomes zero. Hence, all the columns in $[\varphi]$ have distinct pivots.
   \end{proof}  
    Since columns of $[\varphi]$ have distinct pivots by Claim~\ref{claim:distinct-pivot}, their
    columns are not reduced to zero by themselves.
    
    For the $\tilde \pi$-columns, we apply the `per $x$-plane' argument.
    For its total $O(N^3)$ pivot reductions, we spend $O(N^5)$ time per $x$-plane thus
    incurring $O(N^6)$ time over all planes. Then, only the reductions of $\varphi$-columns with
    the $\tilde \pi$-columns need to be accounted for. 

    The columns of $[\varphi]$ have grades equal to the join of the grades of its non-zero rows.
    Then, we can apply the argument used in the proof of Proposition~\ref{cl:one-matrix-reduce} to the
    columns of $[\varphi]$ to conclude that {\sc Trident} reduces these columns using only
    the helper matrix. That means total $O(N^2)\times O(N^2)=O(N^4)$ pivot reductions takes
    only $O(N^4)\times O(N^2)=O(N^6)$ time.
    The space complexity is dominated by the
    input size which is $O(N^4)$ because the kernels while
    reducing $K'$ are not stored and can be discarded as they
    are detected.
\end{proof}
\section{Making {\sc Trident} more efficient}
We now discuss an important strategy that
makes the basic algorithm {\sc Trident} more efficient.


{\bf Grade skipping}:
The algorithm {\sc Trident} as described traverses the grades $G$ of the columns of $\M$ and their joins $J$ as indicated in section~\ref{sec:3-parameter}. 
But, at many grades in $J$, no useful operation may be performed.
This has already been observed for the $2$-parameter case by Figuero et al.\cite{FKR23} 
who proposed to identify a selected set of grades from the joins that are sufficient to visit.
For $3$-parameter, this optimization is even more important as 
the set of joins can easily become prohibitively large.






Our main observation is that we can predict grades that are sufficient to visit for the algorithm to work correctly and thus avoid traversing the entire grid $G \cup J$. In the earlier implementation of {\sc Trident}, we initialize $\pivR$ to $-1$ at each $x$-plane. This forces us to iterate over $J$ to reset $\pivR$ and copy columns from $M$ to $R$. To get around this problem we maintain $\pivM$ and initialize $\pivR$ with $\pivM$ at each $x$-plane. Because of this initialization $\pivR$ may point to empty columns, however, when a column with pivot $r$ exists, we maintain $\pivR(r)=\mathrm{argmin}_{i} (\lowR(i)=r)$. References in $\pivR$ to empty columns of $R$ retain information about the corresponding columns of $M$, allowing us to skip grades. We also reduce the number of columns copied from $M$ to $R$ by deferring each copy until the column has to be modified by adding another column of $R$ to it. Below, we describe the bookkeeping procedure that supports these optimizations.

\begin{figure}[H]
\centerline{\includegraphics[width=0.85\textwidth]{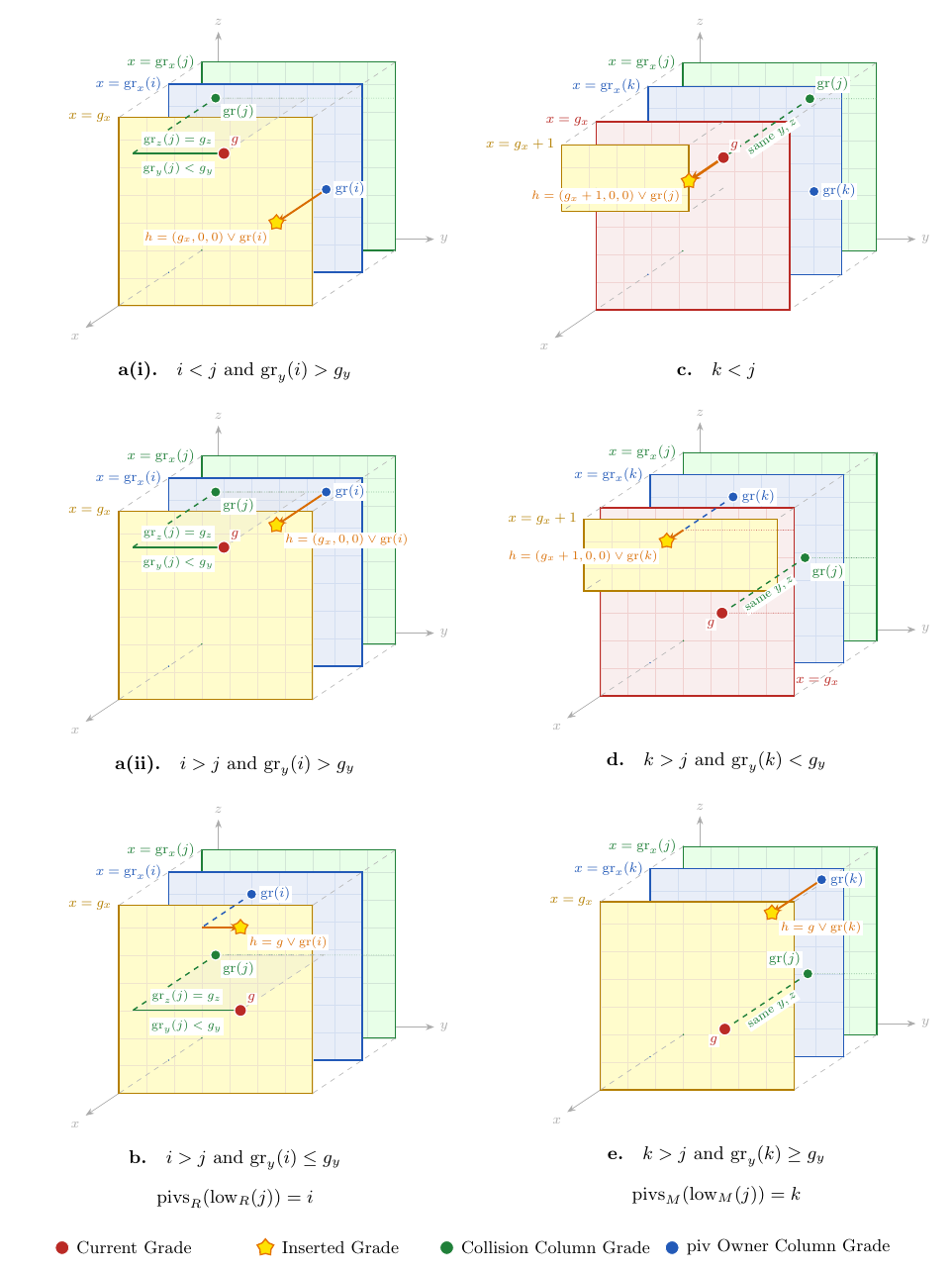}}
\caption{Dynamic insertion of grades in {\sc Trident}}

\label{fig:DynamicInsertion}
\end{figure}

We maintain a min priority queue $T$ that contains all grades $(x,y,z)$ to be $\textit{traversed}$ with the key $(x,y,z)$. The key ensures that the grades from $T$ are popped out in $\leq_{xyz}$ order. The queue $T$ is initialized with the set $G$. We pop a grade $g$ from the priority queue $T$ and inspect all columns that have their grade in the set $\GR(g) \cup \PR(g)$ in $\leq_{zyx}$ order. Suppose that we are at column $j$, with $\lowR(j)=r$ and $\pivR(r)=i$ then we do the steps mentioned in the table until there is no pivot collision or column $j$ becomes empty; also see Figure~\ref{fig:DynamicInsertion}.

\begin{table}[H]
\centering
\small
\renewcommand{\arraystretch}{1.25}
\begin{tabular}{@{}r l l@{}}
\toprule
\textbf{\#} & \textbf{Condition} & \textbf{Action} \\
\midrule
1 & $i = -1$ or $i = j$
  & Set $\pivR(r) = j$ \\
2 & $i < j$ and $\gr_y(i)\leq g_y$
  & $R^j \gets R^j + R^i$ if $j\in \GR(g)$, $M^j \gets M^j + R^i$ if $j\in \PR(g)$ \\
3 & $i \neq j$ and $\gr_y(i) > g_y$
  & Set $\pivR(r) = j$ and insert $(g_x, 0,0)\vee \gr(i)$ into $T$ \\
4 & $i > j$ and $\gr_y(i) \le g_y$
  & Set $\pivR(r) = j$, and\\ 
  &  & if $g_z \ne \gr_z(i)$, insert $g\vee\gr(i)$ into $T$ \\
\bottomrule
\end{tabular}
\label{tab:condact}
\end{table}

Observe that, compared to the previous $\pivR$ update table, there is an additional check with respect to $\gr_y(i)$ that is carried out.
If $j \in \PR(g)$, we take additional actions which are tabled below assuming $\lowM(j)=l$ and $\pivM(l)=k$.


\begin{table}[H]
\centering
\small
\renewcommand{\arraystretch}{1.25}
\begin{tabular}{@{}r l l@{}}
\toprule
\textbf{\#} & \textbf{Condition} & \textbf{Action} \\
\midrule
1 & $k = -1$ or $k = j$
  & Set $\pivM(l) = j$ and copy $M^j$ to $R^j$ \\
2 & $k < j$
  & Insert $(g_x+1,0,0)\vee \gr(j)$ \\
3 & $k > j$ and $\gr_y(k) < g_y$
  & Set $\pivM(l) = j$ and insert $(g_x+1,0,0)\vee \gr(k)$ into $T$ \\
4 & $k > j$ and $\gr_y(k) \ge g_y$
  & Set $\pivM(l) = j$ and if $\gr_z(k) \ne g_z$ insert $g\vee \gr(k)$ into $T$ \\
\bottomrule
\end{tabular}
\label{tab:condact2}
\end{table}

\cancel{
\begin{table}[th]
\centering
\small
\renewcommand{\arraystretch}{1.25}
\begin{tabular}{@{}r l l@{}}
\toprule
\textbf{\#} & \textbf{Condition} & \textbf{Action} \\
\midrule
1 & $k = -1$ or $k = j$
  & Set $\pivM(l) = j$ and copy $M^j$ to $R^j$ \\
2 & $k < j$
  & Insert $(g_x+1, \gr_y(j),\gr_z(j))$ \\
3 & $k > j$
  & Set $\pivM(l) = j$, and \\ 
  & & insert min $g'$ in $\leq_{xyz}$ order into $T$ s.t. $g \leq_{xyz} g'$ and $\gr(k)\leq g'$  \\
\bottomrule
\end{tabular}
\label{tab:condact2}
\end{table}
}

Now we prove that traversing grades as needed shown in the above two tables gives the same result as traversing the entire grid $G\cup J$. Recall that, at each $x$-plane, we initialize $R$ and $\pivR$ with $M$ and $\pivM$, respectively.

\begin{proposition}
    Using a priority queue for grades as described above results in the same output as traversing the entire grid $G \cup J$. 
    \label{prop:grade-skip}
\end{proposition}
\begin{proof}
There are two versions of the algorithm that are presented. In the unoptimized version (UnOpt) we traverse the entire grid $L$ of grades and $\pivR$ is initialized to $-1$ at the beginning of each $x$-plane. On the other hand, in the optimized version (Opt) we have a priority queue of grades that we traverse and $\pivR$ is initialized with $\pivM$ at the start for each $x$-plane.

    Suppose we are at a plane $x=c$. After copying $\pivM$ into $\pivR$, a column $M^i$ such that $\gr(i)<c$ either owns its pivot ($\pivR(\lowM(i))=i$) or needs to be reconsidered at the projection of its grade on the $x=c$ plane, namely at $(c,\gr_y(i), \gr_z(i))$. The table of updates of $\pivM$ takes care of this issue by inserting appropriate grades into the traversal. 
    
    We call a grade $g$ significant if in UnOpt some column addition was performed while traversing $g$. We show that every significant grade is inserted into the priority queue in Opt and $\pivR$ is exactly the same except when it points to empty columns. For notational clarity, we denote the pivot function in Opt as $\hat \pivR$. 

    Suppose we are at a grade $g$ in the traversal. First we prove the following claim:
    \begin{claim*}
        For every $r$, where there is a column $j$ in $R$ s.t. $\lowR(j)=r$ then $\pivR(r)=\hat \pivR(r)$ if we have traversed all significant grades up till $g$.
    \end{claim*}

    \begin{proof}

        We prove it by comparing all the cases in the two tables of $\pivR$ updates.
        By comparing the two tables for $\pivR$ updates, we observe the following:
    \begin{enumerate}
        \item In UnOpt the condition $i<j$ implies that $\gr_y(i)\leq g_y$. So, the second condition in both tables is the same.
        \item In UnOpt $\gr_y(i)>g_y$ is not possible because we are updating $\pivR$ as we traverse in the $x$-plane. Hence, the $3^{rd}$ condition in Opt never happens in UnOpt. Instead it invokes the $1^{st}$ condition in UnOpt as $\pivR$ is initialized to $-1$.
        \item Because of the previous two points we have that the $4^{th}$ condition in Opt is the same as the $3^{rd}$ condition in UnOpt.
    \end{enumerate}
    Hence, if we have traversed all the significant grades in Opt, we get that $\pivR(r)=\hat \pivR(r)$ whenever $\lowR(j)=r$.
    \end{proof}

    Now to prove the Proposition we only need to show that in Opt we are traversing all the significant grades.

    Let $h$ be the smallest grade in $\leq_{xyz}$ order that is significant and has not been inserted into the priority queue. Since $h$ is significant, there exists a non-zero column $j$ with $\gr(j) \in \GR(h)\cup \PR(h)$ such that $\pivR(\lowR(j)) \ne j$.
    Let $\pivR(\lowR(j))=i$. This can happen in two ways. Either column $j$ was never visited or it once owned the pivot and then was displaced by another column.
    If $j$ was never visited this implies that $\gr(j)=h$. Hence, $h$ will be in the priority queue.
    So, then suppose $j$ was visited and was then displaced by another column. Let $k$ be the last column that displaces $j$ at grade $g$ before we reach grade $h$. The only way this could have happened is conditions $3$ or $4$ of $\pivR$ updates were met at grade $g$. We also note that if a non-zero column that has been visited does not own its pivot at the starting of a $x$-plane then its projection is inserted in the traversal. So, WLOG assume that $g_x=h_x$. 
    Looking at the table for $\pivR$ updates in Opt, we see that in both of those cases we can claim: 
    \begin{enumerate}
        \item If $\gr_y(j)>g_y$ then we would have inserted $g'=(g_x,0,0) \vee \gr(j)$ in $T$. Since $j\in \GR(h) \cup \PR(h)$ we have that $\gr(j)\leq h$. Also, $g'$ is traversed before $h$ implying that $g_x\leq h_x$. Therefore, $g'\leq h$. So, $g'$ would have been traversed before $h$. 
        \item If $j > k$ and $\gr_y(j) \leq g_y$ then we would have inserted $g'=g\vee\gr(i)$. Storage order gives \(\gr_z(j)\ge g_z\). If the inequality is strict, the queued grade is \((c,g_y,\gr_z(j))\), again at most \(h\). If the \(z\)-coordinates agree, \(j\) comes after \(k\) in the current column loop, so no insertion is needed.
    \end{enumerate}

    In both cases, if $g'=h$ then we are done. If $g'\ne h$ then $j$ either becomes zero or finishes owning its pivot. But this would violate the condition that $j$ does not own its pivot. Hence, by contradiction we have our result.
\end{proof}

Combining the correctness proof of {\sc Trideb} (Appendix~\ref{sec:proofs}) and Proposition~\ref{prop:Trideb-time}, we get:
\begin{theorem}
Given a $\N^3$-graded free chain complex as in Eq.~\eqref{eq:chain-cpx'}, {\sc Trideb} computes
a presentation of its homology in $O(N^5)$ time and $O(N^4)$ space and minimizes it in $O(N^6)$ time where $N$ is the number of generators
of the free modules defining the chain complex.
\label{thm:trideb}
\end{theorem}
\section{Experiments}
We compare {\sc Trideb}, {\sc Macaulay2} and {\sc Singular} on minimal presentations of $H_0, H_1$ and $H_2$.
The source code, synthetic input generator, and verification scripts are available in the \href{https://zenodo.org/records/24431483?preview=1&token=eyJhbGciOiJIUzUxMiJ9.eyJpZCI6IjI3ZDg4ZGY4LWE0MDItNDJjZi04Nzg0LTQwNGIwM2M4ZWMxNCIsImRhdGEiOnt9LCJyYW5kb20iOiIyMzNlN2NiNTJiY2U2NWZhNWM0MmI2NGE4MjZiOTZlNyJ9.VPS_vRcUwQorqv6RcYDw3xUEg_FR9hmsPqsH9OJ5yrcvtGuisEEbUpI8kD-5ZvZ30PHAwebFY3uwzaV4o5SbqQ}{\textcolor[RGB]{0,70,150}{\uline{{\sc Trideb} software package on Zenodo}}}.

\textbf{Description of Test Data}: We use the density benchmark instances of Alonso et al.~\cite{trifiltration}, which are interlevel Delaunay--\v{C}ech trifiltrations of a codensity function. For each dataset of $S^1$, $S^2$, \textsf{Cube2}, \textsf{Cube3} and \textsf{Torus}, we use four point clouds with $1000,2000,4000$ and $8000$ points. The grades in the SCC2020 files are converted from floating-point values to integers while taking care of ordering. All these trifiltrations are $1$-critical by construction. So, to test for multi-criticality, we generated synthetic data. We use a $5\times5\times5$ mesh with 216 vertices and 750 tetrahedra. We generate $5$ chain complexes by assigning random birth grades to simplices that have $k$ incomparable births per simplex. We generate one input for each of $k=1,2,3$ incomparable birth grades per simplex with $k=1$ as the single-critical control. We compute $H_0, H_1, H_2$ for each of the chain complexes. 

\textbf{Results Summary}:
We run all the tests on {\sc Trident} (version 1.0), {\sc Macaulay2} (version 1.26.06) and {\sc Singular} (version 4.4.1). A Linux machine with Intel Xeon Gold 6248R (3.00GHz) with 48 cores and 1TB of RAM was used; 20 tests were run in parallel. For Dealunay cases there was a timeout of $36$hrs and {\sc Trideb} completed all 240 Delaunay cases, including complexes with
about 11 million simplices. {\sc Macaulay2} and {\sc Singular} returned results for 161 and 108 cases, respectively. The median per-input time ratios (comparator divided by {\sc Trideb}) were $202\times$ for {\sc Macaulay2} and $115\times$ for {\sc Singular}. The corresponding median peak-memory ratios were $17\times$ and $248\times$. For the synthetic data we have timeout of $6$hrs. In Table~\ref{tab:benchmark_synthetic}, we can observe that the speedup increased and peak memory generally rose as $k$ increased, while {\sc Trideb} stayed below $0.24$ seconds in every case.

\newpage

\begingroup
\captionsetup{hypcap=false}
\begin{table}[H]
    \centering
    \includegraphics[width=0.84\linewidth]{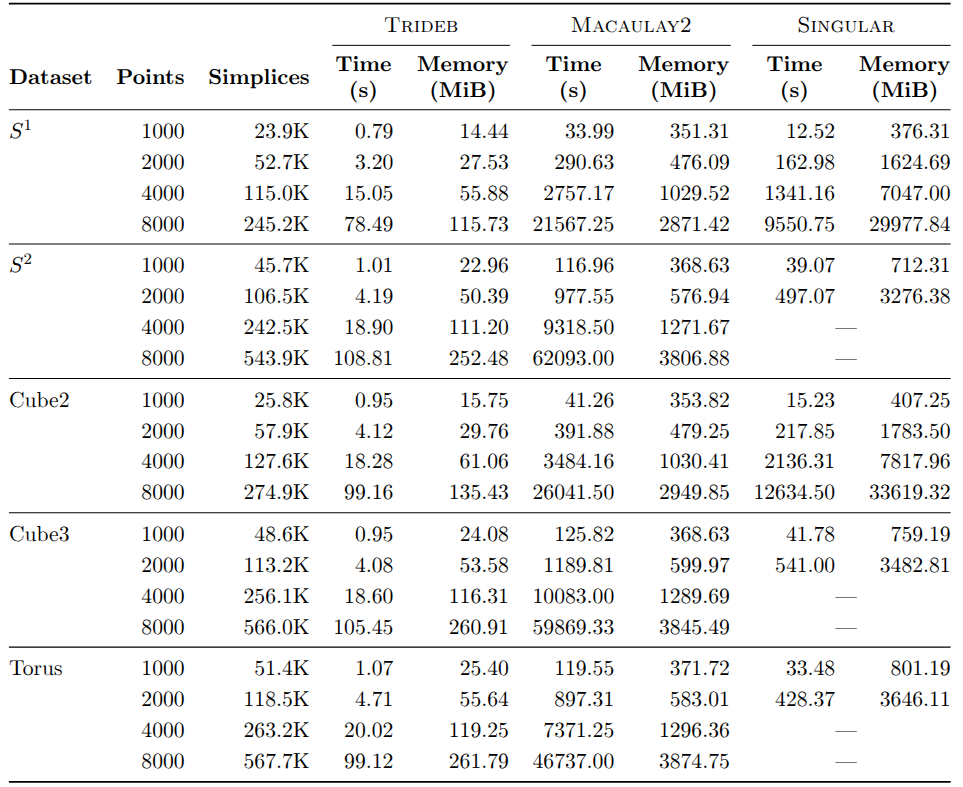}
    \caption{Benchmark comparison for homology dimension 0.}
    \label{tab:benchmark_dim0}
    \medskip
    \includegraphics[width=0.84\linewidth]{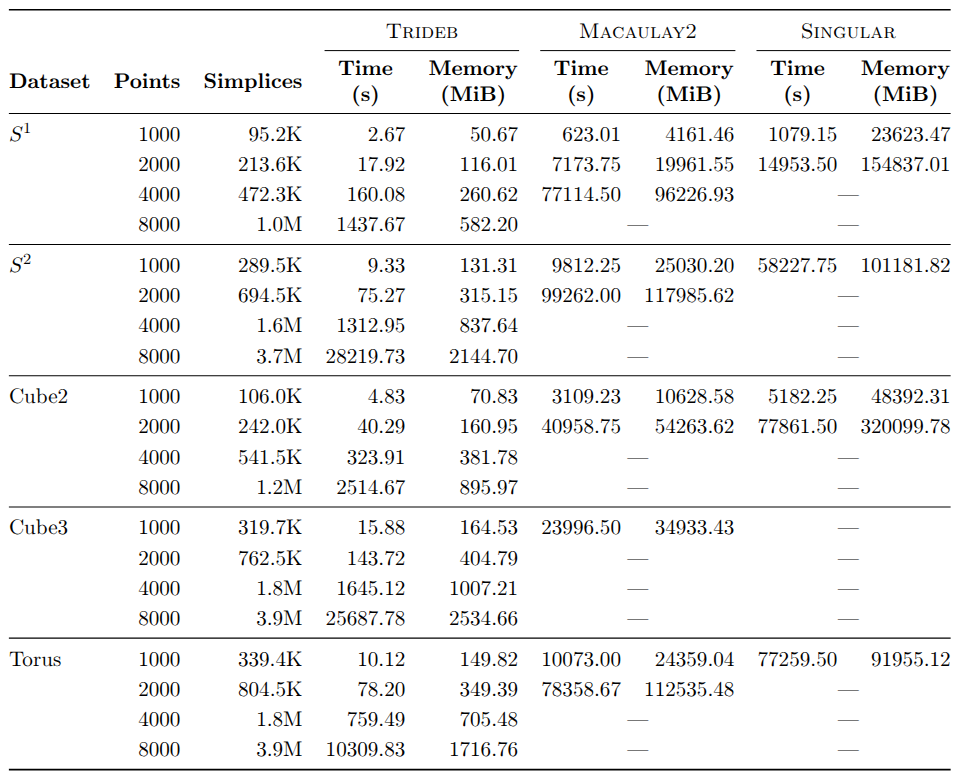}
    \caption{Benchmark comparison for homology dimension 1.}
    \label{tab:benchmark_dim1}
\end{table}
\begin{table}[H]
    \centering
    \includegraphics[width=0.84\linewidth]{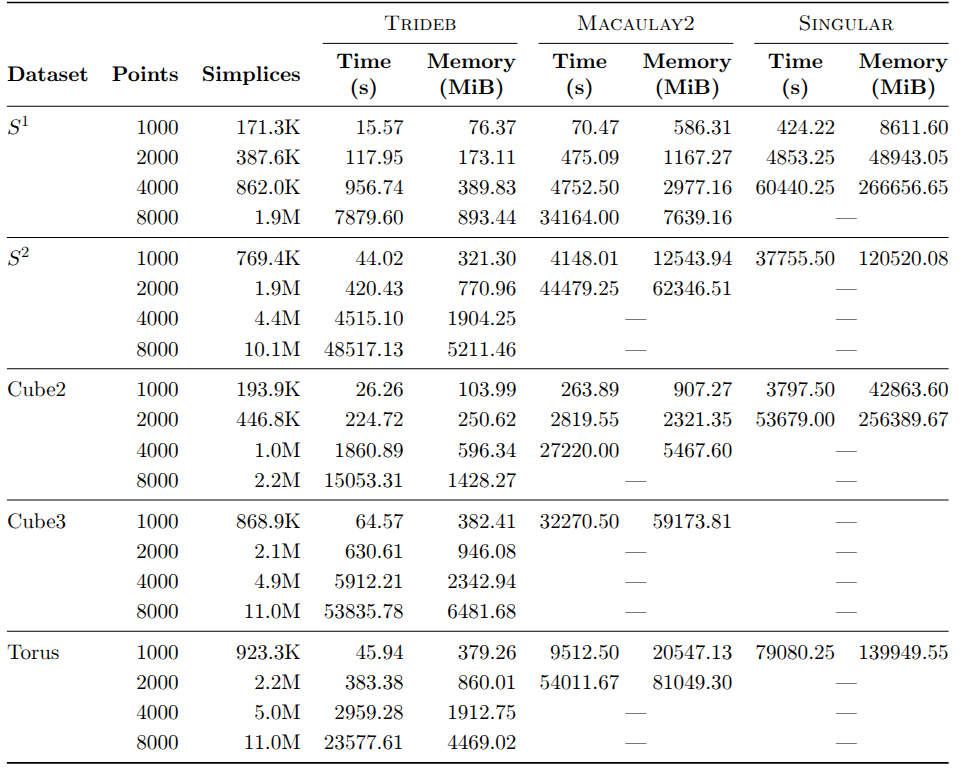}
    \caption{Benchmark comparison for homology dimension 2.}
    \label{tab:benchmark_dim2}
    \medskip
    \includegraphics[width=0.9\linewidth]{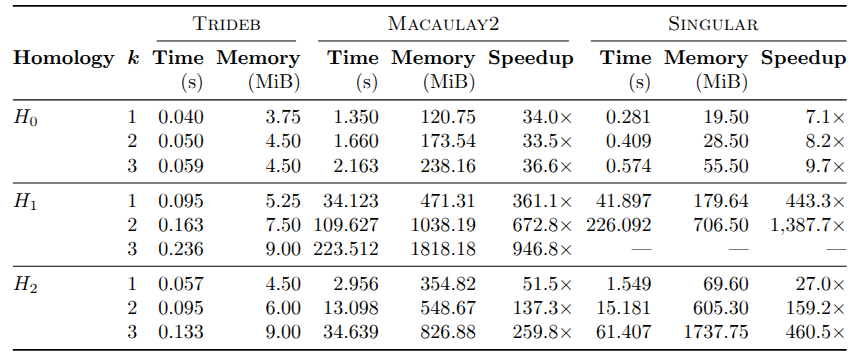}
    \caption{Benchmark on Synthetic Data}
    \label{tab:benchmark_synthetic}
\end{table}
\endgroup

\noindent
{\bf Concluding remarks}: 
We have presented an algorithm {\sc Trideb} that for the first time can handle complexes of size in the range
of millions of simplices to produce a homology presentation in $3$-parameter.
A natural question that arises from this research is whether and how the technique extends to $d$-parameter,
$d>3$. 

\begin{figure}[H]
\centerline{\includegraphics[width=0.9\textwidth]{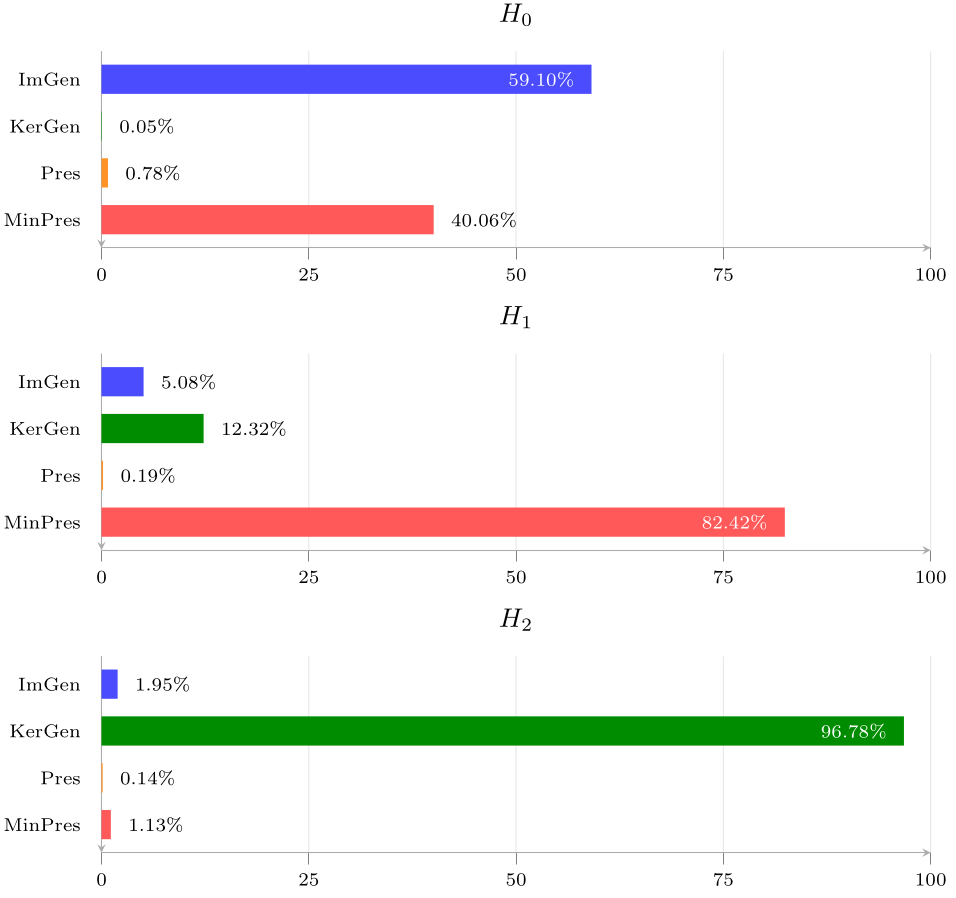}}
\caption{Times of different subroutines in {\sc Trideb}; small {\sc Pres} time is explained in Appendix~\ref{sec:correctness-pres}}
\label{fig:subroutinebreakup}
\end{figure}

\bibliography{lib}
\bibliographystyle{plain}

\subparagraph{AI Statement}

The paper has been completely written by the authors. All of the ideas are theirs. ChatGPT~6 (Chat mode and Codex) was used only to proofread the paper and help in coding the algorithms.

\appendix
\section{Missing proofs}\label{sec:proofs}

\begin{proof}[Main Theorem (Correctness of {\sc Trideb})~\ref{thm:trideb}]
    We will prove the correctness of each individual subroutine, which will translate to correctness of the entire algorithm {\sc Trideb}.

\subsubsection{\textsc{ImGen}}
\label{sec:correctness-imgen}

\begin{proof}
    We show that the output of ImGen$([d_{p+1}])$ is a minimal generating set of the module $\im(d_{p+1})$. Let the output of ImGen$([d_{p+1}])$ be the matrix $I$ where each column represents a generator. We will prove that the matrix $I$ is correctly computed.

    Suppose $v \in \im(d_{p+1})$. This implies that there exist columns $c_1,\dots,c_l$ in $[d_{p+1}]$ such that $v=\sum_{i=1}^l \alpha_ic_i$ where $\alpha_i\in \field[x,y,z]$. We will show that for all $i$ $c_i$ is in the column space of $I$. 
    Let $g=\gr(i)$. Suppose we have just finished processing grade $g$. Trivially $c_i$ is in the column space of $\M_{\leq g}$. Since $R$ is formed by performing LR-column additions in $\M$, and by Proposition \ref{prop:invariants} we have that all columns in matrix $R_{\leq g}$ are $(\M,g)$-reduced just after processing $g$. This implies that column space of $R_{\leq g}$ is same as the column space of $\M_{\leq g}$. Hence, $c_i$ is in the column space of $R_{\leq g}$. Since, the non-zero columns of $R$ are a subset of the columns that were non-zero when $M$ was reduced at their grade. And $I$ contains all the non-zero columns captured at their grade. We have that $c_i$ is in the column space of $I$. So we get that $I$ is a generating set of $\im(d_{p+1})$. 
    
    Now we try to prove minimality. For a column $I^i$ it can only be dependent on columns that have grade less than or equal to it. Consider $I_{\leq g}$, where $g=\gr(i)$. If we reduce this matrix we will get a matrix that has all the columns $(\M,g)$-reduced. $I^i$ was non-zero in this reduced state because of which it was appended to $I$ in the subroutine ImGen. Therefore, $I^i$ is not dependent on any column that has grade less than or equal to it. Hence, $I$ is a minimal generating set of $\im(d_{p+1})$.  
\end{proof}

\subsubsection{\textsc{KerGen}}
\label{sec:correctness-kergen}
\begin{proof}
   We show that the output of KerGen$([d_p])$ is a generating set of the module $\ker(d_p)$. Let the matrix $K$ be the output of KerGen$([d_p])$, where each column represents a generator.

   Fix a grade $g$. We prove by induction on $l$ that every $v \in (\ker(d_p))_g$ supported on the first $l$ indices lies in the $\R$-span of the columns in $K$. For $l=0$, the only such vector is zero. Suppose the claim holds for $l-1$, and let $v$ be supported on the first $l$ indices. If its coefficient at index $l$ is zero, the induction hypothesis applies. Otherwise, $l$ is the rightmost index in the support of $v$.
   Suppose $v\in \ker(d_p)$. This implies that there exist columns $c_1,\dots,c_l$ in $[d_p]$ such that $v$ equals the sum of all the simplices corresponding to the columns and $\sum_{i=1}^lc_i=0$. Let $h$ be the grade where column $l$ becomes zero. Let $w$ be the captured kernel element corresponding to the auxiliary column of $l$ with grade $h$.
   
   Consider the vector $v'=v-x^{g-h}w$, where $x^{g-h}$ is the monomial that lifts $w$ from grade $h$ to grade $g$. $v'$ is in $\ker(d_p)$ and is either zero or has the rightmost index strictly smaller than $l$. By induction on the rightmost index, $v'$ is a linear combination of the columns in $K$. And since $v= v'+x^{g-h}w$, we get that $v$ is also a linear combination of columns in $K$.
\end{proof}

\subsubsection{\textsc{Pres}}
\label{sec:correctness-pres}
\begin{proof}
    The input to {\sc Pres} is $K$ and $I$. We show that the output of {\sc Pres} is a presentation matrix of ${\sf H}_p$. 
    
    The routine {\sc Pres} computes a generating set for kernel of $K$ to produce $[\varphi]$ and along the way also gives us the boundary generators written in terms of cycle generators by reducing $I$ using $K$ to get $[\tilde \pi]$.

    By Lemma~\ref{cl:one-matrix-reduce} we can get $[\varphi]$ by reducing $K$ sequentially with the traversal order $\leq_{xyz}$. By the correctness of {\sc KerGen} we can argue that {\sc Pres} also computes $[\varphi]$ correctly. And $[\tilde \pi]$ can be computed by reducing $I$ columns with $K$ columns at their grade. Since, we required only one matrix to reduce $K$ to get $[\phi]$ {\sc Pres} takes so less time as observed in Figure~\ref{fig:subroutinebreakup}.
\end{proof}

\subsubsection{\textsc{MinPres}}
\label{sec:correctness-minpres}

    This subroutine removes the local pairs and then computes ImGen of the remaining matrix. So, the proof of correctness of ImGen carries forward to this. Local pairs are removed by the standard algorithm found in the literature, like chunk reduction~\cite{Kerber2020FastMP}. If one wants to look at the implementation, then the pseudocode of that subroutine is provided in the next section.

\subsubsection{Putting the subroutines together}

The outputs of \textsc{ImGen} and \textsc{KerGen} give generators of
$\im d_{p+1}$ and $\ker d_p$, respectively.
\textsc{Pres} uses them to construct the presentation of ${\sf H}_p$
from Proposition~\ref{prop:homology-mat}.
\textsc{MinPres} minimizes that presentation while preserving its cokernel.
\end{proof}
\newpage

\section{Pseudocode}
\label{sec:pseudocode}

\begin{algorithm}[H]
\caption{\textsc{ReduceColumn}$(D,j,g)$, where $D\in\{M,R\}$}
\label{alg:reduce-column}
\DontPrintSemicolon
\If{$D=M$ and $M^j\neq0$ and $\pivM(\low(M^j))=j$}{
  $\pivM(\low(M^j))\gets-1$ \hspace{1.1in} \tcp*[h]{Clear $j$'s old pivot in $M$}\;
}
\While(\hspace{1.5in} \tcp*[h]{Updating $\pivR$}){$D^j\ne0$}
{ 
  $r\gets\low(D^j)$; $i\gets\pivR(r)$\;
  \uIf{$i=-1$ \textbf{or} $i=j$}{
    $\pivR(r)\gets j$; \textbf{break}\;
  }
  \uElseIf{$i<j$ \textbf{and} $\gr_y(i)\le g_y$}{
    $D^j\gets D^j+R^i$ 
    \blue{$[V_D^j\gets V_D^j+V_R^i]$}\;
  }
  \uElseIf{$\gr_y(i)>g_y$}{
    $\pivR(r)\gets j$\;
    $T\gets T\cup\{(g_x,0,0)\vee\gr(i)\}$ \hspace{0.3in}\tcp*[h]{Revisit $i$ at its plane projection}\;
    \textbf{break}\;
  }
  \Else{
    \tcp{($i>j$ and $\gr_y(i)\le g_y$)}
    $\pivR(r)\gets j$\;
    \If{$g_z\ne\gr_z(i)$}{$T\gets T\cup\{g\vee\gr(i)\}$\;}
    \textbf{break}\;
  }
}
\If(\hspace{1in}\hspace{0.7in}\tcp*[h]{Updating $\pivM$}){$D=M$}{
  $R^j\gets M^j$; \blue{$[V_R^j\gets V_M^j]$}\;
  \If{$M^j\ne0$}{
    $l\gets\low(M^j)$; $k\gets\pivM(l)$\;
    \uIf{$k=-1$ \textbf{or} $k=j$}{
      $\pivM(l)\gets j$\;
    }
    \uElseIf{$k<j$}{
      $T\gets T\cup\{(g_x+1,0,0)\vee\gr(j)\}$ \hspace{0.2in}\tcp*[h]{Revisit $j$ on the next $x$-plane}\;
    }
    \uElseIf{$\gr_y(k)<g_y$}{
      $\pivM(l)\gets j$\;
      $T\gets T\cup\{(g_x+1,0,0)\vee\gr(k)\}$ \hspace{0.2in}\tcp*[h]{Revisit $k$ on the next $x$-plane}\;
    }
    \Else{
      \tcp{($k>j$ and $\gr_y(k)\ge g_y$)}
      $\pivM(l)\gets j$\;
      \If{$\gr_z(k)\ne g_z$}{$T\gets T\cup\{g\vee\gr(k)\}$\;}
    }
  }
}
\end{algorithm}

For $j\in\GR(g)$ call this routine with $D=R$; for
$j\in\PR(g)$ use $D=M$. For columns in $M$ we first clear their $\pivM$ so that initialization of $\pivR$ in the next plane is correct.

We use a Sort function that rearranges the columns of a matrix in storage order.

\begin{algorithm}[H]
\caption{\textsc{ImGen}$(A)$}
\label{alg:imgen}
\DontPrintSemicolon
\KwOut{Minimal generators of $\operatorname{im}A$.}
$M\gets A$; $N\gets\emptyset$ with the row grades of $A$\;
$T$ initialized with all the column grades of $A$\;
$\pivM(r)\gets-1$ for every row $r$\;
\For{$x\gets0$ \KwTo $X$}{
  $R\gets M$; $\pivR\gets\pivM$\;
  \While{$T$ contains a grade with first coordinate $x$}{
    $g\gets$ remove the least such grade from $T$\;
    \ForEach{$j\in\GR(g)$}{\textsc{ReduceColumn}$(R,j,g)$\;}
    \ForEach{$j\in\PR(g)$}{
      \textsc{ReduceColumn}$(M,j,g)$\;
      \If{$M^j\ne0$ \textbf{and} $\gr(j)=g$}{
        Append $M^j$ to $N$, with grade $g$ \;
      }
    }
  }
}
\Return{$\Sort(N)$}\;
\end{algorithm}
\begin{algorithm}[H]
\caption{\textsc{KerGen}$(A)$}
\label{alg:kergen}
\DontPrintSemicolon
\KwOut{Generators of $\ker A$}
$M\gets A$; $V_M\gets I_{|\Col(A)|}$\;
$K\gets\emptyset$ with row grades $\gr(j)$ where $j\in \Col(A)$\;
$T$ initialized with all the column grades of $A$\;
$\pivM(r)\gets-1$ for every row $r$\;
$\tagcol[j]\gets\mathrm{null}$ for every column $j$ \hspace{0.5in}\tcp*[h]{Remember the last kernel grade}\;
\For{$x\gets0$ \KwTo $X$}{
  $R\gets M$; $V_R\gets V_M$; $\pivR\gets\pivM$\;
  \While{$T$ contains a grade with first coordinate $x$}{
    $g\gets$ remove the least such grade from $T$\;
    \ForEach{$j\in\GR(g)$}{
      \textsc{ReduceColumn}$(R,j,g)$\;
      \If{$R^j=0$ \textbf{and}
          $(\tagcol[j]=\mathrm{null}\ \textbf{or}\ \tagcol[j]\npreceq g)$}{
        Append $V_R^j$ to $K$, with grade $g$; $\tagcol[j]\gets g$\;
      }
    }
    \ForEach{$j\in\PR(g)$}{
      \textsc{ReduceColumn}$(M,j,g)$\;
      \If{$R^j=0$ \textbf{and}
          $(\tagcol[j]=\mathrm{null}\ \textbf{or}\ \tagcol[j]\npreceq g)$}{
        Append $V_R^j$ to $K$, with grade $g$; $\tagcol[j]\gets g$\;
      }
    }
  }
}
\Return{$\Sort(K)$}\;
\end{algorithm}

A column can become zero only at different $x$-planes and with smaller $y$-coordinate. Hence, it suffices to record the last grade for $\tagcol$.

\begin{algorithm}[H]
\caption{\textsc{Pres}$(K,I)$}
\label{alg:presentation}
\DontPrintSemicolon
\KwOut{A presentation of $\operatorname{im}K/\operatorname{im}I$.}
$R\gets K$; $V_R\gets I_{|\operatorname{Col}(K)|}$\;
$P\gets\emptyset$ with row grades equal to the column grades of $K$\;
$T\gets\{\gr(K^j):j\}\cup\{\gr(I^\ell):\ell\}$\;
$\pivR(r)\gets-1$ for every row $r$\;
$\texttt{flag}[j]\gets0$ for every column $j$ \hspace{0.5in}\tcp*[h]{Remember contribution to kernel}\;
\For{$x\gets0$ \KwTo $X$}{
  \While{$T$ contains a grade with first coordinate $x$}{
    $g\gets$ remove the least grade from $T$ in $\leq_{xyz}$ order\;
    \ForEach{$j\in\PR(g)$}{
      \textsc{ReduceColumn}$(R,j,g)$\;
      \If{$R^j=0$ \textbf{and}
          $\texttt{flag}[j]==0$}{
        Append $V_R^j$ to $P$, with grade $g$; $\texttt{flag}[j]\gets1$ \hspace{0.4in}\tcp*[h]{$[\varphi]$ column}\;
      }
    }
    \ForEach{$\ell$ with $\gr(I^\ell)=g$}{
      $c\gets I^\ell$; $d\gets0$\;
      \While{$c\ne0$}{
        $i\gets\pivR(\low(c))$\;
        $c\gets c+R^i$; $d\gets d+V_R^i$\;
      }
      Append $d$ to $P$, with grade $g$ \hspace{1.5in}\tcp*[h]{$[\tilde \pi]$ column}\;
    }
  }
}
\Return{$\Sort(P)$}\;
\end{algorithm}

\begin{algorithm}[H]
\caption{\textsc{MinPres}$(A)$}
\label{alg:minpres}
\DontPrintSemicolon
\KwOut{Minimize the presentation represented by $A$}
$(A,S)\gets $\textsc{RemoveLocalPairs}$(A)$ \hspace{0.2in}\tcp*[h]{Removes local pairs in first syzygy}\;
$A \gets \textsc{ImGen}(A)$ \hspace{1.5in}\tcp*[h]{Removes redundant columns}\;
\Return{$A$}\;
\end{algorithm}

\begin{algorithm}[H]
\caption{\textsc{RemoveLocalPairs}$(P)$}
\label{alg:remove-local-pairs}
\DontPrintSemicolon
\KwIn{A graded matrix $P$}
\KwOut{A matrix $Q$ with the same cokernel, and the surviving original rows $S$.}
$L(r)\gets-1$ for every row $r$; $C\gets\emptyset$\;
$\rho(r)$ contains the row grade of row $r$ in matrix $P$\;
\ForEach(\hspace{0.2in}\tcp*[h]{Find Local Pairs}){column $j$ in increasing index order}{
  \While{$P^j\ne0$ \textbf{and} $\rho(\low_P(j))=\gr(j)$}{
    $r\gets\low_P(j)$\;
    \eIf{$L(r)=-1$}{
      $L(r)\gets j$; $C\gets C\cup\{j\}$; \textbf{break} \;
    }{
      $P^j\gets P^j+P^{L(r)}$\;
    }
  }
}
$S\gets[\,r:L(r)=-1\,]$ in increasing row order\;
$\pi(r)\gets$ the position of $r$ in $S$, for every $r\in S$\;
$Q\gets$ an empty matrix with row grades $\rho[S]$\;
\ForEach(\hspace{0.2in}\tcp*[h]{Delete Local Pairs}){column $j\notin C$ in increasing index order}{
  $c\gets P^j$; $q\gets0$\;
  \While{$c\ne0$}{
    $r\gets\low(c)$\;
    \eIf{$L(r)\ne-1$}{
      $c\gets c+P^{L(r)}$ \;
    }{
      $q\gets q+e_{\pi(r)}$; $c\gets c+e_r$\;
    }
  }
  \If{$q\ne0$}{Append $q$ to $Q$, with grade $\gr(j)$\;}
}
\Return{$(Q,S)$}\;
\end{algorithm}

All unpaired rows, including empty rows, survive local-pair removal. We do preprocessing on the input matrices by removing the local pairs before we call {\sc Imgen} and {\sc KerGen}. This reduces the size of the matrices considerably. In the experiments we do this preprocessing on the inputs of {\sc Macaulay2} and {\sc Singular} as well.

\begin{algorithm}[H]
\caption{{\sc Trideb}$([d_p],[d_{p+1}])$}
\label{alg:trident-pipeline}
\DontPrintSemicolon
\KwOut{A minimal graded presentation of
        $\ker [d_{p}]/\operatorname{im}[d_{p+1}]$.}
$([d_{p+1}],S)\gets\textsc{RemoveLocalPairs}([d_{p+1}])$\hspace{0.3in}\tcp{Preprocessing}

$[d_{p}]\gets [d_{p}][:,S]$\hspace{1.4in}\tcp{Using the same basis for both maps}
$I\gets\textsc{ImGen}([d_{p+1}])$\;
$K\gets\textsc{KerGen}([d_{p}])$\;
$P\gets\textsc{Pres}(K,I)$\;
$P_{\min} \gets \textsc{MinPres}(P)$\;
\Return{$P_{\min}$}\;
\end{algorithm}

\end{document}